\documentclass[12pt]{amsart}
\usepackage{epsfig}
\usepackage{tikz,tikz-cd}
\usepackage{amssymb, amsmath}
\usepackage{amsfonts,graphics,epsfig}
\usepackage{mathrsfs}
\usepackage{pb-diagram, pb-xy}
\usepackage[all]{xy}
\usepackage{comment}
\usepackage{tikz}
\usepackage{tikz-cd}
\usepackage{setspace}
\usepackage[pagewise]{lineno}
\usepackage[left=1.5in,right=1.5in,top=1.5in,bottom=1.5in]{geometry}
\usepackage{color}   
\usepackage{hyperref}
\hypersetup{
    colorlinks=true, 
    linktoc=all,     
    linkcolor=red,
        citecolor=blue,  
}
\usepackage{tcolorbox}
\usepackage{enumitem}
\usepackage{soul}

\DeclareMathOperator{\Pic}{\mathrm{Pic}}
\DeclareMathOperator{\Ex}{\mathrm{Ex}}

\def\mcF{\mathcal F}
\def\mcH{\mathcal H}

\newtheorem{theorem}{Theorem}[section]
\newtheorem{lemma}[theorem]{Lemma}
\newtheorem{proposition}[theorem]{Proposition}
\newtheorem{corollary}[theorem]{Corollary}

\newtheorem{mainthma}{Theorem}

\newtheorem{mainthmb}[mainthma]{Theorem}
\newtheorem{mainthmc}[mainthma]{Theorem}
\newtheorem{mainthmd}[mainthma]{Theorem}
\newtheorem{maincorb}{Corollary}[mainthma]
\newtheorem{maincorc}[maincorb]{Corollary}

\theoremstyle{remark}
\newtheorem{remark}[theorem]{Remark}
\theoremstyle{definition}
\newtheorem{definition}[theorem]{Definition}
\theoremstyle{definition}

\numberwithin{equation}{section}
\theoremstyle{remark}
\newtheorem{claim}[theorem]{Claim}

\theoremstyle{definition}

\def\mbA{\mathbb{A}}
\newcommand{\mbR}{\mathbb{R}}
\newcommand{\mbC}{\mathbb{C}}
\newcommand{\mbZ}{\mathbb{Z}}
\newcommand{\mbQ}{\mathbb{Q}}

\def\mbP{\mathbb{P}}

\def\>{\geq}

\def\subset{\subseteq}

\newcommand{\D}{\Delta}

\def\mcO{\mathcal{O}}

\def\mcE{\mathcal{E}}
\def\mcF{\mathcal{F}}
\def\mcG{\mathcal{G}}
\def\mcH{\mathcal{H}}

\def\mcN{\mathcal{N}}

\def\deg{\operatorname{deg}}

\def\Supp{\operatorname{Supp}}
\def\dim{\operatorname{dim}}

\def\Ex{\operatorname{Ex}}

\def\Spec{\operatorname{Spec}}

\def\ker{\operatorname{ker}}

\def\Pic{\operatorname{Pic}}

\def\min{\operatorname{min}}

\def\hor{\operatorname{\hor}}
\def\ver{\operatorname{\ver}}

\def\ver{\operatorname{\textsubscript{\rm ver}}}
\def\hor{\operatorname{\textsubscript{\rm hor}}}

\author{Priyankur Chaudhuri}
\address{Yau Mathematical Sciences Center, Tsinghua University,Beijing 100084, China.}
\email{pkurisibang@gmail.com}
\email{chaudhurip@mail.tsinghua.edu.cn}

\author{Yuting Liu}
\address{Department of Mathematics, Imperial College London, London, SW7 2AZ, the United Kingdom}
\email{yuting.liu24@imperial.ac.uk}

\title{On the existence of flops for algebraically integrable foliations}

\begin{document}

\begin{abstract}
We study the existence of flops for foliations on \(\mathbb Q\)-factorial klt varieties. For algebraically integrable corank-one foliations with canonical singularities on projective varieties, we show that every flopping curve is tangent to the foliation. Consequently, every flopping contraction admits a \(D\)-flop for any relatively anti-ample \(\mathbb Q\)-Cartier divisor \(D\). We also discuss some other applications. In higher corank, we construct examples of algebraically integrable foliations with canonical singularities on smooth projective varieties for which no \(D\)-flop exists. The exceptional locus is a smooth curve of positive genus and is a log canonical centre of the foliation. We also prove a relative Fano type criterion which shows that excluding such centres from the exceptional locus guarantees the existence of flops, both for algebraically integrable foliations and for corank-one foliations on projective threefolds.

\end{abstract}
\maketitle
\tableofcontents
\section{Introduction}

Minimal models of an algebraic variety need not be unique,
and flops describe the birational transformations that relate
them. It was proved in \cite{Kaw08} that birational
$\mbQ$-factorial terminal minimal models are connected by a
finite sequence of flops.
This result was extended in \cite{Hashi} to log minimal models
obtained by running MMPs from a fixed log canonical pair,
after passing to small birational models when necessary.
These results make flops essential to the comparison of minimal
models and, in particular, to the birational geometry
of Calabi--Yau varieties. However, for a flopping contraction
$f:X\rightarrow Z$ and a $\mathbb Q$-Cartier divisor $D$ such
that $-D$ is $f$-ample, the $D$-flop need not exist in general.
When $X$ has klt singularities, the existence of flops follows
from the existence of flips in \cite{BCHM10}, after a suitable
perturbation of the boundary. This existence result can fail for
log canonical pairs; see \cite[Example 7.7]{Fuj15}. \\

The birational geometry of foliations has developed rapidly
in recent years. Substantial progress has been made on foliations
of corank one in \cite{McQ}, \cite{Spi20}, \cite{CS}, \cite{SS22},
\cite{CM}, \cite{smoothMMP}, and on foliations of rank one in
\cite{CS20}, \cite{foliationadjunction}, \cite{mengchu},
\cite{g-mengchu}. For algebraically integrable foliations, the
minimal model program has been developed in increasingly general
settings in \cite{ACSS}, \cite{CS3}, \cite{CHLX23},
\cite{LMX25}, \cite{CHLMSSX25}. These developments provide a framework for studying the
existence and birational geometry of foliated minimal models.
The foliated MMP can produce non-isomorphic minimal models.
For example, let $Y$ be a variety admitting non-isomorphic
minimal models and let $E$ be an elliptic curve. Taking
products with $E$ yields non-isomorphic foliated minimal
models for the foliation on $Y\times E$ induced by the
projection to $E$. An example in dimension three is also
constructed in Appendix~\ref{nonisoMM}. The comparison
of minimal models leads naturally to the study of flops. For
algebraically integrable foliations, minimal models of an lc
foliated pair on a $\mbQ$-factorial klt variety are connected by
a sequence of flops \cite{CLW25}.
For corank-one foliations on threefolds, the analogous result was
proved in \cite[Theorem~9.2]{CM}.
This naturally leads to the corresponding existence problem for
foliations: if $f:X\to Z$ is a small contraction with
$K_{\mcF}\equiv_f0$ and $D$ is a $\mbQ$-Cartier divisor such
that $-D$ is $f$-ample, does the $D$-flop exist?
Remark~\ref{flop-link} explains how this existence problem relates
to connecting minimal models by flops.
\\

For corank-one foliations on threefolds, $D$-flops exist
in the klt case and, under additional assumptions, in the
F-dlt case \cite[Theorems~1.2 and~1.3]{CMS26}.
The same paper constructs an example of a canonical rank-one
foliation admitting a flopping contraction $f:X\to Z$
and a divisor $D$ such that $-D$ is $f$-ample but the
$D$-flop does not exist
\cite[Theorem~5.2]{CMS26}.\\

We consider algebraically integrable foliations on
$\mbQ$-factorial klt varieties in arbitrary dimension,
and corank-one foliations on $\mbQ$-factorial klt
projective threefolds
without assuming algebraic integrability.
Our first theorem is on foliations induced by
equidimensional projective contractions satisfying
Property~$(*)$.
We prove the existence of $D$-flops under the additional
assumption that every curve contracted by the flopping
contraction is tangent to the foliation.
The definitions of $D$-flops, tangency, and
Property~$(*)$ are recalled in
Section~\ref{sec:preliminaries}.

\begin{mainthma}[=Theorem~\ref{property-star-any-corank}]
\label{intro:thm-a}
Let $X$ be a $\mbQ$-factorial klt quasi-projective variety,
and let $\mcF$ be the foliation induced by an
equidimensional projective contraction
\(
\phi:X\longrightarrow B
\)
satisfying Property~$(*)$.
Let $f:X\to Z$ be a $K_{\mcF}$-flopping contraction,
where $Z$ is normal and quasi-projective.
Assume that every curve contracted by $f$ is tangent
to $\mcF$.

Then $X$ is of Fano type over $Z$.
In particular, for every $\mbQ$-Cartier divisor $D$
such that $-D$ is $f$-ample, the $D$-flop exists.
\end{mainthma}

For canonical algebraically integrable foliations of
corank one on $\mbQ$-factorial klt projective varieties, we prove that the flopping curves are always tangent to the foliation; thus the existence of flops follows from Theorem \ref{intro:thm-a}. We also consider corank-one foliations on projective
threefolds without assuming algebraic integrability.
If the foliation has non-dicritical singularities,
every curve contracted by a small contraction
$f:X\to Z$ to a normal projective variety with
$-K_{\mcF}$ $f$-nef is tangent
to the foliation
(Proposition~\ref{prop:non-dicritical-tangency}). The following
theorem summarizes the resulting geometry of algebraically
integrable corank-one foliations with canonical singularities.

\begin{mainthmb}[=Theorem~\ref{canonical-corank-one-property-star},
Corollary~\ref{canonical-corank-one}, and
Theorem~\ref{K_F-to-K_X}(2)]
\label{intro:thm-b}
Let $X$ be a $\mbQ$-factorial klt projective variety,
and let $\mcF$ be an algebraically integrable foliation
of corank one with canonical singularities.
Then the following statements hold.
\begin{enumerate}[label=\textup{(\arabic*)},ref=\arabic*]
\item\label{intro:b-property-star}
The foliation $\mcF$ is induced by an equidimensional
projective contraction $\phi:X\to B$ to a smooth projective
curve, and satisfies Property~$(*)$ with respect to $\phi$.
\item\label{intro:b-flops}
Let $f:X\to Z$ be a $K_{\mcF}$-flopping contraction,
where $Z$ is normal and quasi-projective.
Then the flopping curves are tangent to $\mcF$. In particular, for every $\mbQ$-Cartier divisor $D$
such that $-D$ is $f$-ample, the $D$-flop exists.

\item\label{intro:b-mmp}
There exists an effective $\mbQ$-divisor $G$ on $X$
such that $(X,G)$ is klt and every $K_{\mcF}$-MMP
is a $(K_X+G)$-MMP.
\end{enumerate}
\end{mainthmb}

The boundary $G$ in Theorem~\ref{intro:thm-b}(\ref{intro:b-mmp}) is chosen independently
of the MMP.
If a foliated MMP ends with a minimal model or a Mori
fibre space, the same model or contraction is a minimal
model or a Mori fibre space for the ordinary pair.
For a log canonical foliated pair $(\mcF,\Delta)$ on a
$\mbQ$-factorial klt projective variety, with $\mcF$
algebraically integrable,
each $(K_{\mcF}+\Delta)$-negative extremal ray is also negative for some
ordinary klt pair, which may depend on the ray.
This is a corollary of
\cite[Theorem~1.2]{LMX25} and
\cite[Theorem~2.4.2]{CHLMSSX25}; see
Theorem~\ref{K_F-to-K_X}(1). \\

We have the following application of this result. It imposes a restriction on the birational geometry of a threefold admitting a Calabi-Yau foliation of corank one.
\begin{maincorb}[=Corollary~\ref{CY-rigidity}]
\label{intro:cor-b1}
    Let $X$ be a projective $\mbQ$-factorial klt threefold and $\mcF$ an algebraically integrable corank one foliation on $X$ with canonical singularities and $K_\mcF \equiv 0$. Then $X$ admits no non trivial small birational contractions.
    
\end{maincorb}
Another application of Theorem \ref{intro:thm-b} is to termination of elementary flops for algebraically integrable corank one foliations with canonical singularities. Theorem \ref{intro:thm-b} can be used to realise the sequence of $K_\mcF$-flops as flips with respect to a klt pair. After that, termination follows from special termination and the ACC for log canonical thresholds.
\begin{maincorb}[=Theorem \ref{termination}]
\label{intro-corb2}
Let $\mcF$ be a corank one algebraically integrable foliation with canonical singularities on a $n$ dimensional projective variety $X$ with $\mbQ$-factorial klt singularities, $D \geq 0$ a $\mbQ$-divisor. Assume termination of flips for classical log canonical pairs holds in dimension $n-1$. Then any sequence $X=X_0 \dashrightarrow X_1 \dashrightarrow X_2 \dashrightarrow \cdots$ of elementary $K_\mcF$-flops which are $D$-flips, where every $X_i$ is projective and each flopping contraction $f_i:X_i\to Z_i$ has normal projective target $Z_i$, terminates.
\end{maincorb}

Our next theorem is a relative Fano type criterion
for both algebraically integrable foliations in
arbitrary dimension and corank-one foliations on
projective threefolds.
The criterion requires that the exceptional locus
contain no lc centre. This is the case $\mathbf M=0$ of
Theorem~\ref{thm:fano-type-no-lc-centres},
which is formulated for generalized foliated quadruples.

\begin{mainthmc}
\label{intro:thm-c}
Let $X$ be a $\mbQ$-factorial klt projective variety,
and let $\mcF$ be a foliation on $X$.
Let $\Delta$ be an effective $\mbQ$-divisor such that
$(\mcF,\Delta)$ is log canonical.
Assume that either $\mcF$ is algebraically integrable,
or $X$ is a projective threefold and $\mcF$ has
corank one.
Let $f:X\to Z$ be a projective birational contraction,
where $Z$ is normal and quasi-projective.
Assume that $-(K_{\mcF}+\Delta)$ is $f$-nef and that
no lc centre of $(\mcF,\Delta)$ is contained in
$\Ex(f)$.

Then $X$ is of Fano type over $Z$.
\end{mainthmc}

Setting $\Delta=0$ yields the following existence result
for flops. The condition on lc centres holds for the
flopping contractions
used to connect two minimal models obtained as MMP outputs;
see Remark~\ref{flop-link}.
\begin{maincorc}[=Corollary~\ref{thm:flops-no-lc-centres}]
\label{c.1}
Let $X$ be a $\mbQ$-factorial klt projective variety,
and let $\mcF$ be a foliation with log canonical
singularities.
Assume that either $\mcF$ is algebraically integrable,
or $X$ is a projective threefold and $\mcF$ has
corank one.
Let $f:X\to Z$ be a $K_{\mcF}$-flopping contraction,
where $Z$ is normal and quasi-projective.
Assume that no lc centre of $\mcF$ is contained in
$\Ex(f)$.

Then $X$ is of Fano type over $Z$.
In particular, for every $\mbQ$-Cartier divisor $D$
such that $-D$ is $f$-ample, the $D$-flop exists.
\end{maincorc}

In every corank at least two, we construct canonical
algebraically integrable foliations of arbitrary positive
rank with flopping contractions admitting no $D$-flop
for any relatively anti-ample $\mbQ$-Cartier divisor $D$.
The exceptional locus can be any prescribed smooth
projective curve of positive genus.\\

The exceptional curve is an lc centre of the foliation,
showing that the assumption on lc centres in Theorem~\ref{intro:thm-c}
cannot be omitted. It also shows that, unlike for algebraically
integrable corank-one foliations with canonical singularities on
$\mbQ$-factorial klt projective varieties,
a flopping curve need not be tangent to the foliation. Thus, from
a flop theoretic viewpoint, the canonical algebraically integrable
corank-one setting is truly exceptional.

\begin{mainthmd}[=Theorem~\ref{thm:corank-two-counterexample}]
\label{intro:thm-d}
Let $C$ be a smooth projective curve of positive genus,
and let $r\geq1$ and $\ell\geq2$ be integers.
There exist a smooth projective $(r+\ell)$-fold $X$,
a smooth projective $\ell$-fold $B$, a normal projective
variety $Z$, and projective contractions
\[
\phi:X\longrightarrow B,\qquad f:X\longrightarrow Z
\]
with the following properties:
\begin{enumerate}[label=\textup{(\arabic*)},ref=\arabic*]
\item
The morphism $\phi$ is equidimensional and induces a
canonical algebraically integrable foliation $\mcF$
of rank $r$ and corank $\ell$ satisfying Property~$(*)$.
Its general fibre is a smooth rational projective variety.

\item
The morphism $f$ is small, $\rho(X/Z)=1$, and
$\Ex(f)=C_0$ is a smooth curve isomorphic to $C$.
Moreover, $K_{\mcF}$ is linearly trivial on a neighbourhood
of $C_0$, and $C_0$ is an lc centre of $\mcF$.

\item
The restriction $\phi|_{C_0}$ is an isomorphism onto
its image.
In particular, $\phi$ does not factor through $f$.

\item
For every $\mbQ$-Cartier divisor $D$ on $X$ such that
$-D$ is $f$-ample, the $D$-flop does not exist.
\end{enumerate}
\end{mainthmd}

Our counterexamples are inspired by the constructions
in \cite[Exercise~96]{Kol08} and
\cite[Example~7.7]{Fuj15}.
In these constructions, a non-torsion line bundle of
degree zero on an elliptic curve is used to construct a
divisorial algebra that is not finitely generated,
preventing the existence of a $D$-flop.
We use the same obstruction to construct canonical
algebraically integrable foliations of every positive
rank and every corank at least two on smooth projective
varieties, with any prescribed smooth projective curve
of positive genus as the exceptional locus.\\

We conclude the introduction by outlining the proofs.
For Theorem~\ref{intro:thm-a}, the tangency assumption implies that
the morphism inducing the foliation is constant on
each fibre of the flopping contraction and hence
factors through it.
Property~$(*)$ supplies a log canonical pair $(X,G)$.
Since $X$ is klt, subtracting a sufficiently small
multiple of the pullback of the associated boundary
on the base produces a klt pair.
The factorisation ensures that its log canonical
divisor remains numerically trivial over the flopping
contraction.
The existence of the $D$-flop then follows from
the minimal model program for klt pairs.\\

For Theorem~\ref{intro:thm-b}(\ref{intro:b-property-star}) and (\ref{intro:b-flops}), we first take a Property~$(*)$
modification
\cite[Theorem~3.10]{ACSS},
\cite[Theorem~2.5.1]{CHLX23}.
Canonicality implies that every exceptional divisor
of this modification is invariant.
Since the foliation has corank one, these divisors
are mapped to points in the base curve.
This allows the morphism inducing the foliation,
together with its Property~$(*)$ structure, to descend
to $X$.
We then perturb $K_{\mcF}$ by a small effective
relatively anti-ample divisor.
Every non-log-canonical centre of the resulting
foliated pair is vertical over the base curve and
is therefore mapped to a point.
The relative cone theorem
\cite[Theorem~2.3.1]{CHLX23},
which extends \cite[Theorem~3.9]{ACSS},
expresses the cone of contracted curves in terms
of the non-log-canonical locus and curves tangent
to the foliation.
Both contributions are contracted by the morphism
to the base curve.
Thus every flopping curve is tangent to the foliation,
and Theorem~\ref{intro:thm-a} applies.\\

For Theorem~\ref{intro:thm-b}(\ref{intro:b-mmp}), Property~$(*)$ provides a klt boundary
$G$ such that $K_X+G$ is $\mbQ$-linearly equivalent to
$K_{\mcF}$ plus the pullback of an ample divisor on
the base curve.
Since every step of a $K_{\mcF}$-MMP is over this curve,
the same boundary $G$ makes every such MMP a
$(K_X+G)$-MMP.
The ample divisor on the base also ensures that a
foliated minimal model is a minimal model of the
ordinary pair.\\

For Theorem~\ref{intro:thm-c}, we choose an $f$-anti-ample Cartier
divisor $D$.
Its relative base locus is contained in $\Ex(f)$
and therefore contains no lc centre.
Using Lemma~\ref{lem:nef-perturbation-lc-centres},
we construct a log canonical generalized foliated
quadruple whose canonical divisor is
$K_{\mcF}+\Delta+tD$ for some sufficiently small $t>0$.
Since $-(K_{\mcF}+\Delta)$ is $f$-nef and $-D$
is $f$-ample, the negative of this perturbed divisor
is $f$-ample. The failure of Bertini's theorem for foliations necessitates carrying out such arguments in the setting of generalised quadruples.\\

In the algebraically integrable case, relative Fano
type now follows from
\cite[Theorem~2.4.2]{CHLMSSX25}.
For corank-one foliations on projective threefolds,
we use the MMP of \cite{CM} to obtain a birational
model $X'$ over $Z$ on which $-K_{X'}$ is relatively
semiample.
From this model, we construct an effective boundary
$\Theta$ on $X$ such that $(X,\Theta)$ is klt and
$K_X+\Theta\equiv_f0$.
Adding a sufficiently small effective $f$-anti-ample
divisor to $\Theta$ then proves that $X$ is of
Fano type over $Z$.
The argument is carried out in
Section~\ref{sec:flops-lc-centres}, where we prove
the more general statement for generalized foliated
quadruples.
Corollary~\ref{c.1} follows from finite generation of
divisorial algebras on varieties of Fano type.\\

For Theorem~\ref{intro:thm-d}, we resolve a rational map between fibre
products of projective bundles over a smooth projective
curve of positive genus.
The map is defined by a monomial in $r+1$ fibre coordinates
and the identity in the remaining fibre coordinates.
It induces a foliation of rank $r$ and corank $\ell$.
The resolution leaves unchanged an open subset isomorphic
to the total space of a vector bundle.
We construct a small contraction of its zero section
and an effective Cartier divisor $D$ such that
$-D$ is relatively ample.
The choice of the non-torsion line bundle makes every
Veronese of the divisorial algebra associated with any
relatively anti-ample $\mbQ$-Cartier divisor non-finitely
generated, so none of the corresponding flops exists.\\

The zero section is also an lc centre of the foliation,
and adding any positive multiple of $D$ makes the
foliated pair non-log-canonical along it.
Its image in the base is a curve.
Thus the non-log-canonical contribution to the cone
theorem can contain a contracted curve that is not
tangent to the foliation.
This explains why the tangency argument used in
Theorem~\ref{intro:thm-b}(\ref{intro:b-flops}) does not extend to higher corank.\\

\noindent\textbf{AI declaration:}
Theorems~\ref{intro:thm-a}, \ref{intro:thm-b}, and
\ref{intro:thm-c}, together with Corollaries ~\ref{c.1} and \ref{intro-corb2}
were proved by the authors without AI assistance. The ideas
behind the constructions in
Theorem~\ref{intro:thm-d} and Section~\ref{nonisoMM} are
due to the authors; ChatGPT 6 Astra was used to complete
the details. The authors subsequently revised the exposition
and verified all of these arguments. Corollary ~\ref{intro:cor-b1} was suggested by ChatGPT 6 Astra,
which also assisted in its proof.\\

ChatGPT 6 Astra was also used to assist in checking the
arguments throughout the paper and improving its exposition.
The authors take full responsibility for the content
and mathematical correctness of the paper.\\

\noindent\textbf{Acknowledgements.}
We thank Paolo Cascini for suggesting the problem and for
his valuable advice and support.
We also thank Caucher Birkar, Roktim Mascharak and Calum Spicer
for fruitful discussions.
This work started during YL's visit to Tsinghua University
in the summer of 2026.
He thanks Tsinghua University for its hospitality
and acknowledges support from the Heilbronn Institute
for Mathematical Research and Imperial College London.
PC was partly supported by the Shuimu fellowship and
he thanks the Yau Mathematical Sciences Center,
Tsinghua University for providing financial support
and excellent working conditions.
\section{Notation and preliminaries}
\label{sec:preliminaries}

We work over $\mbC$. A variety is an integral separated
scheme of finite type over $\mbC$.
A contraction is a proper surjective morphism between
normal varieties with connected fibres.
For a projective contraction $f:X\to Z$, we write
$D\equiv_f0$ if $D$ has intersection zero with every
curve contracted by $f$.
The notation $D_1\sim_{\mbR,Z}D_2$ denotes
$\mbR$-linear equivalence modulo pullbacks of
$\mbR$-Cartier divisors from $Z$.

\subsection{Foliations and their singularities}

\begin{definition}
A foliation $\mcF$ of rank $r$ on a normal variety $X$
is a coherent subsheaf
\(
T_{\mcF}\subset T_X
\)
which is saturated and closed under the Lie bracket.
Its corank is $\dim X-r$.
The canonical divisor of $\mcF$ is the Weil divisor
class determined by
\[
\mcO_X(-K_{\mcF})
\simeq
\left(\bigwedge^rT_{\mcF}\right)^{**}.
\]
The foliation is algebraically integrable if its
general leaves are algebraic, or equivalently if
it is induced by a dominant rational map.
\end{definition}

If $\phi:X\to B$ is a dominant morphism, the foliation
induced by $\phi$ is the saturation of the kernel
of its differential. For a birational morphism
$\mu:Y\to X$, we denote the induced foliation on
$Y$ by $\mu^{-1}\mcF$.

\begin{definition}
A reduced subvariety $W\subset X$ is $\mcF$-invariant
if every local section of $T_{\mcF}$ preserves the
ideal sheaf of $W$.
For a prime divisor $E$ on a birational model of $X$,
we put
\[
\epsilon(E)=
\begin{cases}
0,&\text{if $E$ is invariant under the induced foliation},\\
1,&\text{otherwise}.
\end{cases}
\]
\end{definition}

\begin{definition}\label{def:foliated-singularities}
A foliated pair $(\mcF,\Delta)$ consists of a foliation
$\mcF$ on a normal variety $X$ and an effective
$\mbQ$-divisor $\Delta$ such that
$K_{\mcF}+\Delta$ is $\mbQ$-Cartier.

Let $\mu:Y\to X$ be a birational morphism and set
$\mcF_Y=\mu^{-1}\mcF$.
For a $\mu$-exceptional prime divisor $E$, its
discrepancy is defined by
\[
K_{\mcF_Y}+\mu_*^{-1}\Delta
=
\mu^*(K_{\mcF}+\Delta)
+\sum_E a(E,\mcF,\Delta)E.
\]
For a prime divisor $E$ on $X$, we set
$a(E,\mcF,\Delta)=-\operatorname{coeff}_E\Delta$.

The pair $(\mcF,\Delta)$ is log canonical if
\[
a(E,\mcF,\Delta)\geq-\epsilon(E)
\]
for every prime divisor $E$ over $X$.
The foliation $\mcF$ is canonical if
$a(E,\mcF)\geq0$ for every exceptional prime
divisor $E$ over $X$.
\end{definition}

\begin{definition}\label{def:foliated-lc-centre}
A prime divisor $E$ over $X$ is an lc place of
$(\mcF,\Delta)$ if the pair is log canonical at
the generic point of its centre and
\[
a(E,\mcF,\Delta)=-\epsilon(E).
\]
Its centre on $X$ is called an lc centre.
We denote by $\operatorname{Nlc}(\mcF,\Delta)$
the union of the centres of divisors satisfying
\[
a(E,\mcF,\Delta)<-\epsilon(E).
\]
\end{definition}

In particular, a canonical foliation may have lc
centres: an invariant exceptional divisor of
discrepancy zero is an lc place.

We recall the form of Property~$(*)$ used for
foliations with zero boundary; see
\cite[Definitions~2.13 and~3.5]{ACSS}.

\begin{definition}\label{def:property-star}
Let $X$ be a normal $\mbQ$-factorial variety,
and let $\mcF$ be induced by an equidimensional
projective contraction $\phi:X\to B$.
We say that $\mcF$ satisfies Property~$(*)$
with respect to $\phi$ if there exists a reduced
divisor $\Sigma\subset B$ such that:
\begin{enumerate}
\item
The pair $(B,\Sigma)$ is log smooth.

\item
Writing
\(
G:=(\phi^*\Sigma)_{\mathrm{red}},
\)
for every closed point $b\in B$ and every reduced
divisor $\Sigma'\geq\Sigma$ such that
$(B,\Sigma')$ is log smooth near $b$, the pair
\[
\bigl(X,G+\phi^*(\Sigma'-\Sigma)\bigr)
\]
is log canonical near $\phi^{-1}(b)$.
\end{enumerate}
The divisor $G$ is called an associated divisor.
\end{definition}

Taking $\Sigma'=\Sigma$ shows that $(X,G)$ is
log canonical.
Moreover, \cite[Proposition~3.6]{ACSS} implies
\[
K_{\mcF}\sim_{\mbR,B}K_X+G.
\]
These are the consequences of Property~$(*)$
used in the proof of
Theorem~\ref{property-star-any-corank}.

\subsection{Tangency and flops}

For algebraically integrable foliations, we use
tangency in the sense of \cite[Section~3.4]{ACSS}.
If $\mcF$ is induced by an equidimensional contraction
$\phi:X\to B$, a curve is tangent to $\mcF$ if and
only if it is contained in a fibre of $\phi$;
see \cite[Lemma~3.3(3)]{ACSS} and the definition
preceding it.
This convention also applies to curves contained
in the singular locus of the foliation.

\begin{definition}\label{def:flop}
Let $\mcF$ be a foliation on a normal variety $X$
with $K_{\mcF}$ $\mbQ$-Cartier.
A $K_{\mcF}$-flopping contraction is a small
projective birational contraction
\(
f:X\longrightarrow Z
\)
such that $K_{\mcF}\equiv_f0$.

Let $D$ be a $\mbQ$-Cartier divisor on $X$ such
that $-D$ is $f$-ample.
A $D$-flop of $f$ is a birational map
\(
\chi:X\dashrightarrow X^+
\)
over $Z$, which is an isomorphism in codimension
one, such that $X^+$ is normal, the induced
morphism $f^+:X^+\to Z$ is projective and small,
and the strict transform
\(
D^+:=\chi_*D
\)
is $\mbQ$-Cartier and $f^+$-ample.
\end{definition}

\begin{definition}
Let $f:X\to Z$ be a projective contraction.
The variety $X$ is of Fano type over $Z$ if
there exists an effective $\mbQ$-divisor $\Theta$
such that $(X,\Theta)$ is klt and
$-(K_X+\Theta)$ is $f$-ample.
\end{definition}

\section{Existence of flops under a tangency assumption}
\label{sec:tangency}

\begin{theorem}\label{property-star-any-corank}
Let $X$ be a $\mbQ$-factorial klt quasi-projective variety and let
$\mcF\subset T_X$ be an algebraically integrable foliation induced
by an equidimensional projective contraction $\phi:X\to B$
satisfying Property~$(*)$. Let $f:X\to Z$ be a
$K_{\mcF}$-flopping contraction, where $Z$ is normal and
quasi-projective. Assume that every curve contracted by $f$
is tangent to $\mcF$.
Then $X$ is of Fano type over $Z$. In particular, for every
$\mbQ$-Cartier divisor $D$ such that $-D$ is $f$-ample, the
prescribed $D$-flop exists.
\end{theorem}

\begin{proof}
Fix a $\mbQ$-Cartier divisor $D$ such that $-D$ is $f$-ample.
By the tangency assumption and \cite[Lemma~3.3(3)]{ACSS},
every curve contracted by $f$ is also contracted by $\phi$.
Since the fibres of $f$ are projective and connected,
$\phi$ is constant on each fibre. The rigidity lemma
therefore implies the existence of a morphism $h:Z\to B$ such that
\(
\phi=h\circ f.
\)

Let $\Sigma\subset B$ be the reduced divisor associated with the
Property~$(*)$ structure, and write
\[
G=\Supp\phi^*\Sigma=\sum_iG_i,
\qquad \phi^*\Sigma=\sum_i m_iG_i.
\]
By \cite[Lemma~2.14 and Proposition~3.6]{ACSS}, $(X,G)$ is
log canonical and $K_X+G\sim_{\mbR,B}K_{\mcF}$.
If $G=0$, set $\Theta=0$. Otherwise, choose a positive
rational number $c<\min_i(1/m_i)$ and put
$\Theta:=G-c\phi^*\Sigma$.
Since $m_i\geq1$, we have
$0\leq\Theta\leq(1-c)G$.
For every prime divisor $E$ over $X$,
\[
\begin{aligned}
a(E,X,(1-c)G)+1
&=c\bigl(a(E,X,0)+1\bigr)\\
&\quad +(1-c)\bigl(a(E,X,G)+1\bigr)>0.
\end{aligned}
\]
Thus $(X,(1-c)G)$ is klt, and hence $(X,\Theta)$ is klt.
When $G=0$, this follows directly from the assumption on $X$.
Since $\phi=h\circ f$, all divisors pulled back from $B$
are numerically trivial over $Z$. Hence
\[
K_X+\Theta\equiv_fK_{\mcF}\equiv_f0.
\]

Since $f$ is birational and $Z$ is quasi-projective,
adding the pullback of a sufficiently ample divisor on $Z$
defines an effective $\mbQ$-Cartier divisor
$H\sim_{\mbQ,Z}D$.
For a sufficiently small positive rational number $\eta$, the pair
$(X,\Theta+\eta H)$ remains klt and
$-(K_X+\Theta+\eta H)\equiv_f-\eta H$
is $f$-ample. Thus $X$ is of Fano type over $Z$.

The relative finite-generation and ample-model results of
\cite{BCHM10} produce the $D$-ample model over $Z$.
Since $f$ is small, no divisor can be contracted over $Z$
in a $D$-MMP: such a divisor would already be exceptional
over $Z$. The resulting ample model is therefore small
over $Z$, and the strict transform of $D$ is relatively
ample. This is the prescribed $D$-flop.
\end{proof}
We next show that the tangency assumption is automatic
when the foliation has corank one.

\begin{lemma}\label{F-klt}
Let $X$ be a $\mbQ$-factorial klt variety, and let
$\mcF\subset T_X$ be a foliation
induced by a dominant morphism $\phi:X\to B$ to a normal
variety. If an irreducible subvariety $W\subset X$
dominates $B$, then $W$ is not an lc centre of $\mcF$.
\end{lemma}

\begin{proof}
Let $E$ be a prime divisor over $X$ with centre $W$,
and choose a log resolution $\pi:X'\to X$ on which
$E$ appears. Set $\mcF'=\pi^{-1}\mcF$ and $\phi'=\phi\circ\pi$.
Since $W$ dominates $B$, so does $E$.
In particular, $E$ is not $\mcF'$-invariant and
$\epsilon(E)=1$.

By generic smoothness
\cite[Corollary~III.10.7]{Har77}, there is a nonempty
smooth open subset $B^\circ\subset B$ such that
$\phi':(\phi')^{-1}(B^\circ)\longrightarrow B^\circ$
is smooth.
Replacing $B$ by $B^\circ$ and $X$ and $X'$ by
their inverse images does not change the discrepancies
of $E$, since $E$ dominates $B$.
We retain the same notation for these restrictions. Then
\[
K_{\mcF'}=K_{X'}-(\phi')^*K_B,
\qquad
K_{\mcF}=K_X-\phi^*K_B,
\]
where the second equality follows by pushing forward under $\pi$.
Since $\phi'=\phi\circ\pi$, it follows that
\[
\begin{aligned}
K_{\mcF'}-\pi^*K_{\mcF}
&=K_{X'}-(\phi')^*K_B
  -\pi^*(K_X-\phi^*K_B)\\
&=K_{X'}-\pi^*K_X.
\end{aligned}
\]
Comparing the coefficients of $E$ and using that
$X$ is klt, we obtain
\[
a(E,\mcF)=a(E,X)>-1=-\epsilon(E).
\]
This holds for every prime divisor over $X$ with
centre $W$, so $W$ is not an lc centre of $\mcF$.
\end{proof}

\begin{proposition}\label{property-star-corank-one}
Let $X$ be a $\mbQ$-factorial klt quasi-projective variety,
and let $\mcF$ be the foliation induced by an
equidimensional projective contraction
\(
\phi:X\longrightarrow B
\)
to a smooth curve, satisfying Property~$(*)$.
Let $f:X\to Z$ be a $K_{\mcF}$-flopping contraction,
where $Z$ is normal and quasi-projective.

Then every curve contracted by $f$ is tangent to $\mcF$,
and $\phi$ factors through $f$.
Consequently, $X$ is of Fano type over $Z$, and for every
$\mbQ$-Cartier divisor $D$ such that $-D$ is $f$-ample,
the $D$-flop exists.
\end{proposition}

\begin{proof}

Choose an effective $\mbQ$-Cartier divisor $H$ such that
$-H$ is $f$-ample. Such a divisor is obtained by adding
the pullback of a sufficiently ample divisor on $Z$
to an $f$-anti-ample divisor.
Since $X$ is klt, we may choose a positive rational
number $\delta$ such that $(X,\delta H)$ is klt.

We first show that every irreducible component of
\(
N:=\operatorname{Nlc}(\mcF,\delta H)
\)
is vertical over $B$.
Let $E$ be a prime divisor over $X$ whose centre
dominates $B$. Then $\epsilon(E)=1$.
By the discrepancy comparison in the proof of
Lemma~\ref{F-klt},
$a(E,\mcF)=a(E,X)$.
Including the boundary shows
\[
\begin{aligned}
a(E,\mcF,\delta H)
&=a(E,\mcF)-\delta\operatorname{ord}_E(H)\\
&=a(E,X)-\delta\operatorname{ord}_E(H)\\
&=a(E,X,\delta H)>-1=-\epsilon(E).
\end{aligned}
\]
Therefore no non-log-canonical centre dominates $B$.
Since $B$ is a curve, every irreducible component of
$N$ is mapped to a point.

We apply the relative cone theorem for algebraically
integrable foliations
\cite[Theorem~2.3.1]{CHLX23}; see also
\cite[Theorem~3.9]{ACSS} for the projective case.
Since
$K_{\mcF}+\delta H\equiv_f\delta H$
is $f$-anti-ample, its non-negative part in
$\overline{\operatorname{NE}}(X/Z)$ is zero.
Hence $\overline{\operatorname{NE}}(X/Z)$ is generated,
after taking closure, by classes of curves contained
in $N$ and by rays generated by rational curves
tangent to $\mcF$.

Every curve contained in $N$ is contracted by $\phi$.
The tangent rational curves are also contracted by
$\phi$, by \cite[Lemma~3.3(3)]{ACSS}.
If $A$ is an ample divisor on $B$, it follows that
\(
\phi^*A\cdot\alpha=0\) for every \(\alpha\in
\overline{\operatorname{NE}}(X/Z).\)
Thus every curve contracted by $f$ is contracted by
$\phi$ and, since $\phi$ is equidimensional, is tangent
to $\mcF$.

The fibres of $f$ are projective and connected.
Since $\phi$ contracts every curve in each fibre,
it is constant on that fibre.
The rigidity lemma therefore implies the existence of a morphism
$h:Z\to B$ such that
\(
\phi=h\circ f.
\)
The remaining assertions follow from
Theorem~\ref{property-star-any-corank}.
\end{proof}

We also prove a consequence of foliated subadjunction
for corank-one foliations on threefolds.
Here non-dicritical singularities and tangency are
understood as in
\cite[Definitions~2.17 and~2.24]{Spi20}.
In particular, an irreducible curve $C$ is tangent
to the foliation if every prime divisor over $X$
with centre $C$ is invariant.

\begin{proposition}\label{prop:non-dicritical-tangency}
Let $X$ be a $\mbQ$-factorial klt projective threefold,
and let $\mcF$ be a corank-one foliation with
non-dicritical singularities.
Let $f:X\to Z$ be a small projective birational
contraction to a normal projective variety.
If $-K_{\mcF}$ is $f$-nef, then every curve
contracted by $f$ is tangent to $\mcF$.

In particular, this conclusion holds for every
$K_{\mcF}$-flopping contraction with normal projective target.
\end{proposition}

\begin{proof}
Suppose that an irreducible curve $C$ contracted
by $f$ is transverse to $\mcF$.
Choose a Cartier divisor $D$ such that $-D$
is $f$-ample.
Since $f$ is an isomorphism outside $\Ex(f)$,
we may choose an ample Cartier divisor $A$ on $Z$
sufficiently positive that the base locus of
\(\mathcal V=|D+f^*A|\)
is contained in $\Ex(f)$.
Let $\mathfrak a$ be its base ideal.

Every section in $\mathcal V$ vanishes along $C$,
since
$(D+f^*A)\cdot C=D\cdot C<0$.
As $f$ is small, $\dim X=3$ and $X$ is klt, the log canonical threshold over generic point of $C$,
\(c=\operatorname{lct}_{\eta_C}(X,\mathfrak a)\),
is positive and is computed by a prime divisor
with centre $C$.

Let $\mu:Y\to X$ be a log resolution of
$(X,\mathfrak a)$, and write
$\mathfrak a\mcO_Y=\mcO_Y(-E)$.
Choose an integer $k>c$ and a general member $H$
of the linear system spanned by products of $k$
sections defining $\mathcal V$.
Then
\[
H\sim k(D+f^*A),
\qquad
\mu^*H=H_Y+kE,
\]
where $H_Y$ is a general member of a base-point-free
linear system.
Set
\(
\Delta=\frac{c}{k}H.
\)
The definition of $c$ and Bertini's theorem show
that $(X,\Delta)$ is log canonical near $\eta_C$
and has an lc place with centre $C$.

By \cite[Lemma~3.11]{Spi20}, the foliated and
ordinary discrepancies agree for divisors
with centre $C$, since $C$ is transverse to
$\mcF$.
Thus the same assertions hold for
$(\mcF,\Delta)$ above the generic point of $C$.
Foliated subadjunction
\cite[Theorem~4.5]{Spi20} therefore implies
$(K_{\mcF}+\Delta)\cdot C\geq0$.
On the other hand,
\[
(K_{\mcF}+\Delta)\cdot C
=K_{\mcF}\cdot C+cD\cdot C<0,
\]
because $-K_{\mcF}$ is $f$-nef and $-D$ is
$f$-ample.
This is a contradiction.
\end{proof}

\begin{remark}
By \cite[Theorem~11.3]{CS21}, a corank-one foliation
on a $\mbQ$-factorial klt projective threefold has
non-dicritical singularities if it is canonical
or F-dlt.
Proposition~\ref{prop:non-dicritical-tangency}
therefore applies in both cases, without assuming
algebraic integrability.
\end{remark}
\section{Birational geometry of corank one canonical foliations}
\label{sec:corank-one}

We prove that a canonical algebraically integrable
foliation of corank one on a $\mbQ$-factorial klt
projective variety is induced by an equidimensional
projective contraction satisfying Property~$(*)$.
The existence of flops then follows from
Proposition~\ref{property-star-corank-one}.
We also construct a single klt boundary for which
every foliated MMP is an MMP for the resulting
ordinary pair.

\begin{theorem}\label{canonical-corank-one-property-star}
Let $X$ be a $\mbQ$-factorial klt projective variety,
and let $\mcF$ be an algebraically integrable foliation
of corank one with canonical singularities.
Then there exist a smooth projective curve $B$
and an equidimensional projective contraction
\(
\phi:X\longrightarrow B
\)
which induces $\mcF$ and with respect to which
$\mcF$ satisfies Property~$(*)$.
\end{theorem}

\begin{proof}
Take a $\mbQ$-factorial Property~$(*)$ modification
\[
\mu:(X',\mcF',\Delta')
\longrightarrow(X,\mcF,0),
\]
whose existence follows from
\cite[Theorem~3.10]{ACSS}; see also
\cite[Theorem~2.5.1]{CHLX23}.
Then $X'$ is klt, and $\mcF'$ is induced by an
equidimensional projective contraction
\(
\phi':X'\longrightarrow B'.
\)
Since $\mcF$ has corank one, $B'$ is a smooth
projective curve.
Since $\mcF$ is log canonical, we have
\[
K_{\mcF'}+\Delta'=\mu^*K_{\mcF},
\qquad
\Delta'=\sum_E\epsilon(E)E,
\]
where the sum runs over the $\mu$-exceptional
prime divisors.

For every such divisor $E$, comparison of coefficients shows that
$a(E,\mcF)+\epsilon(E)=0$.
Canonicality implies $a(E,\mcF)\geq0$, so
$a(E,\mcF)=\epsilon(E)=0$.
Consequently, every $\mu$-exceptional prime divisor
is $\mcF'$-invariant, $\Delta'=0$, and
\(
K_{\mcF'}=\mu^*K_{\mcF}.
\)

Every $\mcF'$-invariant prime divisor is mapped
by $\phi'$ to a point.
We show that $\phi'$ descends to $X$.

Choose a $\mu$-ample Cartier divisor $H$ on $X'$.
The divisor $H_X:=\mu_*H$ is $\mbQ$-Cartier because
$X$ is $\mbQ$-factorial.
Set
$E_H:=\mu^*H_X-H$.
This divisor is $\mu$-exceptional, and $-E_H$ is
$\mu$-ample.
By the negativity lemma, $E_H\geq0$.
For every curve $C$ contracted by $\mu$,
$E_H\cdot C=-H\cdot C<0$.
Thus $C$ is contained in a $\mu$-exceptional prime
divisor, and hence $\phi'$ contracts $C$.

It follows that $\phi'$ is constant on every fibre
of $\mu$.
By the rigidity lemma, there is a morphism
$\phi:X\longrightarrow B'$ such that $\phi'=\phi\circ\mu$.
This is a projective contraction and induces $\mcF$.
Moreover, a dominant morphism to a smooth curve
has fibres of pure codimension one, so $\phi$
is equidimensional.

We next descend Property~$(*)$.
Let $\Sigma\subset B'$ be the reduced divisor
associated with the Property~$(*)$ structure upstairs,
and set
\[
G'=\bigl((\phi')^*\Sigma\bigr)_{\mathrm{red}},
\qquad
G=\mu_*G'
  =(\phi^*\Sigma)_{\mathrm{red}}.
\]
By \cite[Proposition~3.6]{ACSS},
\[
K_{X'}+G'\sim_{\mbR,B'}K_{\mcF'}
=\mu^*K_{\mcF}.
\]
Since $\phi'=\phi\circ\mu$, this implies
$K_{X'}+G'\equiv_\mu0$.
The divisor
$\Gamma:=(K_{X'}+G')-\mu^*(K_X+G)$
is therefore $\mu$-exceptional and numerically
trivial over $X$.
Applying the negativity lemma to both $\Gamma$
and $-\Gamma$, we obtain
\[
K_{X'}+G'=\mu^*(K_X+G).
\]
In particular, $(X,G)$ is log canonical.

Let $b\in B'$ be a closed point, and let
$\Sigma^+\geq\Sigma$ be a reduced divisor such that
$(B',\Sigma^+)$ is log smooth near $b$.
We have
\[
K_{X'}+G'+(\phi')^*(\Sigma^+-\Sigma)
=
\mu^*\bigl(
K_X+G+\phi^*(\Sigma^+-\Sigma)
\bigr).
\]
Property~$(*)$ upstairs implies that the pair on
$X'$ is log canonical near $(\phi')^{-1}(b)$.
The displayed equality then implies that
$\bigl(X,G+\phi^*(\Sigma^+-\Sigma)\bigr)$
is log canonical near $\phi^{-1}(b)$.
Thus $\phi$ satisfies Property~$(*)$.
\end{proof}

\begin{corollary}\label{canonical-corank-one}
Let $X$ be a $\mbQ$-factorial klt projective variety,
and let $\mcF$ be an algebraically integrable foliation
of corank one with canonical singularities.
Let $f:X\to Z$ be a $K_{\mcF}$-flopping contraction,
where $Z$ is normal and quasi-projective.

Then every curve contracted by $f$ is tangent to
$\mcF$, and $X$ is of Fano type over $Z$.
In particular, for every $\mbQ$-Cartier divisor $D$
such that $-D$ is $f$-ample, the $D$-flop exists.
\end{corollary}

\begin{proof}
By Theorem~\ref{canonical-corank-one-property-star},
the foliation $\mcF$ is induced by an equidimensional
projective contraction to a smooth projective curve
satisfying Property~$(*)$.
The assertions therefore follow from
Proposition~\ref{property-star-corank-one}.
\end{proof}

\begin{remark}\label{rem:corank-one-weaker-singularities}
In Theorem~\ref{canonical-corank-one-property-star}
and Corollary~\ref{canonical-corank-one}, the assumption
that $\mcF$ is canonical can be replaced by the
following two conditions:
\begin{enumerate}
\item
$\mcF$ is log canonical.

\item
Every lc place of $\mcF$ is invariant.
\end{enumerate}
Indeed, every exceptional prime divisor $E$ of a
Property~$(*)$ modification
$\mu:(X',\mcF',\Delta')\to(X,\mcF,0)$
is an lc place.
The second condition therefore implies
$\epsilon(E)=0$ and $a(E,\mcF)=0$.
Consequently, $\Delta'=0$ and
$K_{\mcF'}=\mu^*K_{\mcF}$.
These are the only consequences of canonicality used
in the proof of
Theorem~\ref{canonical-corank-one-property-star}.
The descent of $\phi'$ and Property~$(*)$ therefore
remains valid, and the flop statement again follows
from Proposition~\ref{property-star-corank-one}.

By \cite[Definition~2.9 and Lemma~2.10]{LMX25},
the two conditions above are equivalent to
$a(E,\mcF)>-1$
for every prime divisor $E$ over $X$.
This is the definition of klt foliations used in
\cite{LMX25}.
It differs from the convention requiring
$a(E,\mcF)>-\epsilon(E)$ for every prime divisor
$E$ over $X$.
Under this weaker assumption, the existence of a
contraction inducing a corank-one algebraically
integrable foliation is also proved in
\cite[Theorem~10.9(1)]{LMX25}.
\end{remark}

The following rigidity-type result is a consequence of the
preceding tangency argument. It shows the non-existence of small
contractions from threefolds admitting a Calabi--Yau corank-one
foliation.
\begin{corollary}\label{CY-rigidity} Let $X$ be a projective $\mbQ$-factorial klt threefold and $\mcF$ an algebraically integrable corank one foliation on $X$ with canonical singularities and $K_\mcF \equiv 0$. Then $X$ admits no non trivial small birational contractions.
    
\end{corollary}

\begin{proof}
Suppose that $f:X\to Z$ is a non-trivial small birational
contraction. By
Theorem~\ref{canonical-corank-one-property-star}, $\mcF$ is
induced by an equidimensional projective contraction
$\phi:X\to B$ to a smooth projective curve.

If $C$ is contracted by $f$, applying the tangency argument
in the proof of Proposition~\ref{property-star-corank-one}
over an affine neighbourhood of $f(C)$ shows that $C$ is
tangent to $\mcF$. Hence $\phi(C)$ is a point.

By \cite[Theorem~1.5]{Dru}, there is a finite
quasi-\'{e}tale morphism
\[
\tau:S\times B'\longrightarrow X,
\]
where $S$ is a surface with klt singularities and $B'$ is
a smooth projective curve, such that $\tau^{-1}\mcF$ is
induced by the projection $p:S\times B'\to B'$. Set
$h=\phi\circ\tau$. Since the induced foliations agree,
$h$ is constant on a general fibre of $p$. Fix $s_0\in S$
and define $q(t)=h(s_0,t)$. Then $h=q\circ p$ on a dense
open subset, and hence everywhere. Since $h$ is surjective
and $B'$ is projective, $q:B'\to B$ is finite.

Choose a curve $C\subset X$ contracted by $f$. By the paragraph above, $\phi(C)$ is a point. Hence some
component of $\tau^{-1}(C)$ dominating $C$ has the form
$C'\times\{t_0'\}$ for a curve $C'\subset S$ and a point
$t_0'\in B'$. By the rigidity lemma, after replacing $B'$
by an open neighbourhood $V$ of $t_0'$, the restriction
of $f\circ\tau$ to $C'\times V$ factors as
\[
C'\times V\longrightarrow V\xrightarrow{\gamma}Z.
\]
Since $\tau$ is finite,
\[
W:=\overline{\tau(C'\times V)}\subset X
\]
is a surface, while $f(W)\subset\overline{\gamma(V)}$ has
dimension at most one, contradicting the smallness of $f$.

\end{proof}

We next compare foliated MMPs with MMPs for ordinary
klt pairs.
For canonical algebraically integrable foliations of
corank one on $\mbQ$-factorial klt projective varieties,
the boundary can be chosen independently
of the MMP.

\begin{theorem}\label{K_F-to-K_X}
Let $(X,\mcF,\D)$ be a log canonical algebraically
integrable foliated triple on a normal projective
variety $X$.
Suppose that $(X,B)$ is klt for some divisor
$0\leq B\leq\D$.
Then the following statements hold.

\textup{(1)}
For every $(K_{\mcF}+\D)$-negative extremal ray
$R\subset\overline{\operatorname{NE}}(X)$,
there exists an effective divisor $\D'$ such that
$(X,\D')$ is klt and
$(K_X+\D')\cdot R<0$.

\textup{(2)}
Assume in addition that $X$ is $\mbQ$-factorial and
$\mcF$ has corank one and canonical singularities.
Then there exists an effective $\mbQ$-divisor $G$
on $X$ such that $(X,G)$ is klt and every
$K_{\mcF}$-MMP is a $(K_X+G)$-MMP.
\end{theorem}

\begin{proof}
We first prove \textup{(1)}.
By \cite[Theorem~1.2]{LMX25}, there exists a contraction
$c_R:X\longrightarrow Z$
of the extremal ray $R$.
Since $R$ is $(K_{\mcF}+\D)$-negative,
$-(K_{\mcF}+\D)$ is ample over $Z$.
Moreover, $X$ is potentially klt because $(X,B)$
is klt.
Thus \cite[Theorem~2.4.2]{CHLMSSX25} implies that
$X$ is of Fano type over $Z$.
Consequently, there exists $\D'\geq0$ such that
$(X,\D')$ is klt and $-(K_X+\D')$ is ample over $Z$.
In particular,
$(K_X+\D')\cdot R<0$.

We now prove \textup{(2)}.
Since $X$ is $\mbQ$-factorial and $(X,B)$ is klt,
the variety $X$ is klt.
By Theorem~\ref{canonical-corank-one-property-star},
there is an equidimensional projective contraction
$\phi:X\longrightarrow C$
to a smooth projective curve which induces $\mcF$
and satisfies Property~$(*)$.

Let $\Sigma$ be the reduced divisor on $C$
associated with Property~$(*)$.
We may enlarge $\Sigma$ by finitely many general
points while preserving Property~$(*)$.
Choose these points so that
$\deg(K_C+\Sigma)>0$.
Set
\[
T=(\phi^*\Sigma)_{\mathrm{red}},
\qquad
G=T-\epsilon\phi^*\Sigma,
\]
where $\epsilon>0$ is a sufficiently small rational
number such that $G\geq0$ and
$L_C:=K_C+(1-\epsilon)\Sigma$
is ample.
Since $(X,T)$ is log canonical, $X$ is klt, and
$0\leq G\leq(1-\epsilon)T$,
the pair $(X,G)$ is klt.

By the canonical divisor formula in
\cite[Proposition~3.6]{ACSS},
\[
K_X+T
\sim_{\mbQ}
K_{\mcF}+\phi^*(K_C+\Sigma).
\]
Hence
\[
K_X+G
\sim_{\mbQ}
K_{\mcF}+\phi^*L_C.
\]

Consider any $K_{\mcF}$-MMP
\[
X=X_0\dashrightarrow X_1\dashrightarrow\cdots,
\]
and denote the induced foliation and the transform
of $G$ on $X_i$ by $\mcF_i$ and $G_i$, respectively.
Canonicality is preserved by this MMP.
We show inductively that each $X_i$ admits a morphism
$\phi_i:X_i\longrightarrow C$
inducing $\mcF_i$, that $(X_i,G_i)$ is klt, and that
\[
K_{X_i}+G_i
\sim_{\mbQ}
K_{\mcF_i}+\phi_i^*L_C.
\]
These assertions hold for $i=0$.

Let $c_i:X_i\to Z_i$ be the extremal contraction
associated with the next step.
By the cone theorem
\cite[Theorem~3.9]{ACSS}, its contracted ray is
generated by a curve tangent to $\mcF_i$.
Since $\phi_i$ is a morphism to a smooth curve,
it is equidimensional.
Thus \cite[Lemma~3.3(3)]{ACSS} implies that this
curve is contracted by $\phi_i$.
Intersecting with the pullback of an ample divisor
on $C$ shows that every curve contracted by $c_i$
is also contracted by $\phi_i$.
By the rigidity lemma, there is a morphism
$h_i:Z_i\longrightarrow C$ such that $\phi_i=h_i\circ c_i$.
It follows that
$K_{X_i}+G_i \sim_{\mbQ,Z_i}K_{\mcF_i}$,
so $c_i$ is also $(K_{X_i}+G_i)$-negative.

If the step is a divisorial contraction, set
$\phi_{i+1}=h_i$.
If it is a flip with flipped contraction
$c_i^+:X_{i+1}\to Z_i$, set
$\phi_{i+1}=h_i\circ c_i^+$.
In either case, the transforms satisfy
\[
K_{X_{i+1}}+G_{i+1}
\sim_{\mbQ}
K_{\mcF_{i+1}}+\phi_{i+1}^*L_C.
\]
In the flipping case, this identity shows that
$K_{X_{i+1}}+G_{i+1}$ is ample over $Z_i$.
Thus the step is a step of the $(K_X+G)$-MMP,
and $(X_{i+1},G_{i+1})$ remains klt.
This completes the induction.

If the foliated MMP ends with a Mori fibre space,
the same contraction is a Mori fibre space for
the ordinary pair, since the two canonical divisors
are relatively $\mbQ$-linearly equivalent.
If it ends on a model where $K_{\mcF_i}$ is nef,
then
$K_{X_i}+G_i \sim_{\mbQ} K_{\mcF_i}+\phi_i^*L_C$
is also nef because $L_C$ is ample.
\end{proof}

As an application of Theorem \ref{K_F-to-K_X}, we have the following result on termination of \emph{elementary} flops for corank one algebraically integrable foliations with canonical singularities. Recall that a flop is called \emph{elementary} if the associated flopping contraction has relative Picard rank one.

\begin{theorem}\label{termination}
Let $\mcF$ be a corank one algebraically integrable foliation with canonical singularities on a $n$ dimensional projective variety $X$ with $\mbQ$-factorial klt singularities, $D \geq 0$ a $\mbQ$-divisor. Assume termination of flips for classical log canonical pairs holds in dimension $n-1$. Then any sequence $X=X_0 \dashrightarrow X_1 \dashrightarrow X_2 \dashrightarrow \cdots$ of elementary $K_\mcF$-flops which are $D$-flips, where every $X_i$ is projective and each flopping contraction $f_i:X_i\to Z_i$ has normal projective target $Z_i$, terminates.
    
\end{theorem}

\begin{proof}
    By Theorem \ref{canonical-corank-one-property-star}, $\mcF$ is induced by a contraction $\phi:X \to C$ satisfying Property ($*$). Let $\pi_i: X_i \dashrightarrow X_{i+1}$ denote the $i$-th flip. As observed in the proof of Theorem \ref{K_F-to-K_X}, there exist a $\mbQ$-divisor $G \geq 0$ on $X$ and an ample $\mbQ$-divisor $L_C$ on $C$ such that $(X,G)$ is klt and $K_X+G \sim_{\mbQ}K_\mcF+\phi^*L_C$. Choose a rational number $\delta > 0$ such that $(X, B:=G+\delta D)$ is still klt. We claim that $\pi_i: X_i \dashrightarrow X_{i+1}$ is a sequence of $(K_X+B)$-flips. Indeed, let $X_i \xrightarrow{f_i}Z_i \xleftarrow{f_{i}^+} X_{i+1}$ be the $i$-th flopping and flopped contractions. Assume inductively that $X_i$ is $\mbQ$-factorial, $(X_i,B_i)$ is klt, $\mcF_i$ is canonical, and $\phi_i:X_i\to C$ is a projective contraction inducing $\mcF_i$ with $K_{X_i}+G_i\sim_{\mbQ}K_{\mcF_i}+\phi_i^*L_C$. These assertions hold for $i=0$. Since the induced foliation $\mcF_i$ on $X_i$ has canonical singularities, the curves contracted by $f_i$ are vertical with respect to $\phi_i:X_i \to C$. Thus $\phi_i$ factors through $f_i$; in particular, all flops take place over the same curve $C$. Write $\phi_i=h_i\circ f_i$ and set $\phi_{i+1}=h_i\circ f_i^+$. Then $\phi_{i+1}$ is a contraction inducing $\mcF_{i+1}$. On $X_i$, we have $K_{X_i}+G_i\sim_\mbQ K_{\mcF_i}+\phi_i^*L_C$. Since $K_{\mcF_i}+\phi_i^*L_C \equiv_{Z_i}0$, it follows that $K_{X_i}+G_i \equiv_{Z_i}0$ and thus $K_{X_i}+B_i \equiv_{Z_i}\delta D_i$ for all $i$.
Since $K_{X_i}+G_i\equiv_{Z_i}0$ and
$-(K_{X_i}+B_i)$ is $f_i$-ample, the relative
base-point-free theorem implies that $K_{X_i}+G_i$
is $\mbQ$-linearly equivalent to the pullback of a
$\mbQ$-Cartier divisor on $Z_i$.
Taking strict transforms, we obtain
$K_{X_{i+1}}+G_{i+1}\equiv_{Z_i}0$.
Therefore
$K_{X_{i+1}}+B_{i+1}\equiv_{Z_i}\delta D_{i+1}$
is ample over $Z_i$.
Thus $\pi_i$ is a $(K_{X_i}+B_i)$-flip, and
$(X_{i+1},B_{i+1})$ is klt. Moreover, $X_{i+1}$ is $\mbQ$-factorial because
$\pi_i$ is a flip of the $\mbQ$-factorial klt pair
$(X_i,B_i)$.
Since
$K_{\mcF_i}\sim_{\mbQ}
K_{X_i}+G_i-\phi_i^*L_C$
and $\phi_i$ factors through $f_i$, the descent of
$K_{X_i}+G_i$ also implies that $K_{\mcF_i}$
is $\mbQ$-linearly equivalent to a pullback from $Z_i$.
Hence $\pi_i$ is $K_{\mcF_i}$-crepant, and
$\mcF_{i+1}$ remains canonical.
Taking strict transforms also yields
$K_{X_{i+1}}+G_{i+1}
\sim_{\mbQ}K_{\mcF_{i+1}}+\phi_{i+1}^*L_C$,
completing the induction.\\

   We conclude by applying Birkar's termination criterion
\cite[Lemma~3.2]{Bir07}; see also the ordinary-pair case
of \cite[Theorem~4.1 and Remark~4.2]{CT23}.
Under special termination and ACC for log canonical
thresholds, this criterion implies termination of
a sequence of flips of a $\mbQ$-factorial klt pair
whenever the strict transform of a fixed effective
$\mbQ$-Cartier divisor is relatively anti-ample at
every step.

Put $n=\dim X$.
By taking products with smooth projective varieties, the
assumed termination in dimension $n-1$ implies termination
of $\mbQ$-factorial klt flips in every dimension at most
$n-1$. Hence special termination in dimension $n$ follows
from \cite[Theorem~1.1]{LMT23}. The ACC for log canonical
thresholds holds by \cite[Theorem~1.1]{HMX14}.
The argument above identifies this sequence
with a sequence of $(K_X+B)$-flips over $C$, where
$(X,B)$ is $\mbQ$-factorial and klt.
Since $D\geq0$ and $-D_i$ is $f_i$-ample for every $i$,
the criterion applies and the sequence terminates.
\end{proof}

\section{Existence of flops when the exceptional locus contains no lc centre}
\label{sec:flops-lc-centres}

We prove a relative Fano type criterion for log canonical
algebraically integrable generalized foliated quadruples.
The corresponding result also holds for corank-one generalized
foliated quadruples on projective threefolds, without assuming
algebraic integrability.
The existence of flops follows as a corollary.

We use generalized foliated quadruples as in
\cite[Appendix~A]{LMX25}.
Let $\pi:X\to U$ be a projective morphism between normal
quasi-projective varieties.
A $\mbQ$-b-Cartier b-divisor $\mathbf M$ over $X$ is
represented by a $\mbQ$-Cartier divisor $M_Y$ on a
projective birational model $\mu:Y\to X$; its traces
on higher models are the pullbacks of $M_Y$.
We write
$\mathbf M=\overline{M_Y}$, $\mathbf M_Y=M_Y$, and $\mathbf M_X=\mu_*M_Y$.
We say that $\mathbf M$ is nef over $U$ if $M_Y$ is nef
with respect to the composite morphism $\pi\circ\mu:Y\to U$.
If $\mathbf M_X$ is $\mbQ$-Cartier, we say that
$\mathbf M$ descends to $X$ if
$M_Y=\mu^*\mathbf M_X$.
More generally, $\mathbf M$ descends to $X$ near a point
$x\in X$ if there is an open neighbourhood $V\subset X$
of $x$ such that
\[
M_Y|_{\mu^{-1}(V)}
=
(\mu|_{\mu^{-1}(V)})^*(\mathbf M_X|_V).
\]

A generalized foliated quadruple $(X,\mcF,\Delta,\mathbf M)$
over $U$ consists of a foliation $\mcF$ on $X$, an effective
$\mbQ$-divisor $\Delta$, and a $\mbQ$-b-Cartier b-divisor
$\mathbf M$ which is nef over $U$, such that
$K_{\mcF}+\Delta+\mathbf M_X$
is $\mbQ$-Cartier.
On a sufficiently high birational model $\mu:Y\to X$
to which $\mathbf M$ descends, write
\[
K_{\mcF_Y}+B_Y+\mathbf M_Y
=\mu^*(K_{\mcF}+\Delta+\mathbf M_X),
\qquad
\mcF_Y=\mu^{-1}\mcF.
\]
For a prime divisor $P$ on such a model, we set
$a(P,\mcF,\Delta,\mathbf M) =-\operatorname{coeff}_P(B_Y)$.
The generalized foliated quadruple is log canonical if
$a(P,\mcF,\Delta,\mathbf M)\geq-\epsilon(P)$
for every prime divisor $P$ over $X$.
An lc place is a prime divisor for which equality holds,
and the quadruple is log canonical at the generic point
of its centre. Its centre on $X$ is an lc centre.
We use the term sub-log canonical when the same discrepancy
inequalities hold without requiring the boundary to be effective.
When $\mathbf M=0$, these definitions agree with those
for the foliated triple $(X,\mcF,\Delta)$. We also use ordinary generalized pairs.
For an effective $\mbQ$-divisor $B$ such that
$K_X+B+\mathbf M_X$ is $\mbQ$-Cartier, write
\[
K_Y+B_Y^{\mathrm{ord}}+\mathbf M_Y
=\mu^*(K_X+B+\mathbf M_X)
\]
on a sufficiently high model to which $\mathbf M$
descends.
The generalized pair $(X,B,\mathbf M)$ is
generalized klt if every coefficient of
$B_Y^{\mathrm{ord}}$ is strictly less than one.
This can be checked on a log resolution on which
$\mathbf M$ descends.

\begin{lemma}\label{lem:nef-perturbation-lc-centres}
Let $(X,\mcF,\Delta,\mathbf M)$ be a log canonical
generalized foliated quadruple over $U$.
Assume that either $\mcF$ is algebraically integrable,
or $\dim X=3$ and $\mcF$ has corank one.
Let $B\geq0$ be an effective $\mbQ$-Cartier divisor
on $X$, and let $\mathbf N$ be a $\mbQ$-b-Cartier
b-divisor over $X$ which is nef over $U$ and whose
trace $\mathbf N_X$ is $\mbQ$-Cartier.
Assume that no lc centre of $(X,\mcF,\Delta,\mathbf M)$
is contained in $\operatorname{Supp}B$, and that
$\mathbf N$ descends to $X$ near the generic point
of every lc centre.

Then $(X,\mcF,\Delta+tB,\mathbf M+t\mathbf N)$
is log canonical for all sufficiently small rational
numbers $t>0$.
\end{lemma}

\begin{proof}
Choose a foliated log resolution $\mu:Y\to X$ of
$(X,\mcF,\Delta+B)$ on which both $\mathbf M$ and
$\mathbf N$ descend.
Such a resolution exists by
\cite[Definition~6.2.3 and the discussion following it]{CHLX23}
in the algebraically integrable case, and by
\cite[Remark~3.2]{CS21} in the corank-one threefold case.
Write
\[
L=K_{\mcF}+\Delta+\mathbf M_X,
\qquad
K_{\mcF_Y}+B_Y+\mathbf M_Y=\mu^*L,
\]
and set
\[
E=\mu^*(B+\mathbf N_X)-\mathbf N_Y.
\]
The divisor
\(
\mu^*\mathbf N_X-\mathbf N_Y
\)
is $\mu$-exceptional, and its negative is $\mu$-nef.
By the negativity lemma,
$\mu^*\mathbf N_X-\mathbf N_Y\geq0$.
Since $B\geq0$, it follows that $E\geq0$.

Let $\Gamma$ be the reduced divisor consisting of the
strict transforms of the components of $\Delta+B$
and all $\mu$-exceptional prime divisors.
Both $B_Y$ and $E$ are supported on $\Gamma$.
Set
$\Gamma^{\mathrm{ninv}} =\sum_{P\subset\Gamma}\epsilon(P)P$.
The foliated triple
$(Y,\mcF_Y,\Gamma^{\mathrm{ninv}})$ is log canonical:
this follows from \cite[Lemma~6.2.2]{CHLX23}
in the algebraically integrable case, and from
\cite[Lemma~3.3]{CS21} in the corank-one threefold case.

Let $P$ be a prime component of $E$.
We claim that
\[
a(P,\mcF,\Delta,\mathbf M)>-\epsilon(P).
\]
Otherwise, $W=\mu(P)$ is an lc centre of
$(X,\mcF,\Delta,\mathbf M)$.
By assumption, there is an open neighbourhood $V$
of the generic point of $W$ such that $B|_V=0$
and $\mathbf N$ descends to $V$.
Consequently,
$E|_{\mu^{-1}(V)}=0$.
Since $P$ dominates $W$, this contradicts
$P\subset\operatorname{Supp}E$.

For each prime component $P$ of $E$, put
$b_P=\operatorname{coeff}_P(B_Y)$ and $e_P=\operatorname{coeff}_P(E)>0$.
In particular, $b_P<\epsilon(P)$.
There are only finitely many components of $E$, so
we can choose a rational number $t_0>0$ such that
$t_0e_P<\epsilon(P)-b_P$
for every such $P$.
For $0<t\leq t_0$, all coefficients of $B_Y+tE$
along $\operatorname{Supp}E$ are therefore less
than the corresponding $\epsilon(P)$.
Along the other components of $\Gamma$, the
coefficients are unchanged and are at most
$\epsilon(P)$ by log canonicity of the original
generalized foliated quadruple.
Thus
\[
B_Y+tE\leq\Gamma^{\mathrm{ninv}}.
\]
It follows that $(Y,\mcF_Y,B_Y+tE)$ is sub-log canonical.
Since both nef parts descend to $Y$, the same holds
for
$(Y,\mcF_Y,B_Y+tE,\mathbf M+t\mathbf N)$.
Finally,
\[
\begin{aligned}
K_{\mcF_Y}+B_Y+tE+\mathbf M_Y+t\mathbf N_Y
&=\mu^*\bigl(L+t(B+\mathbf N_X)\bigr)\\
&=\mu^*\bigl(
K_{\mcF}+\Delta+tB+\mathbf M_X+t\mathbf N_X
\bigr).
\end{aligned}
\]
Hence $(X,\mcF,\Delta+tB,\mathbf M+t\mathbf N)$
is log canonical.
\end{proof}
\begin{lemma}\label{lem:corank-one-relative-fano}
Let $X$ be a $\mbQ$-factorial klt projective threefold,
and let $f:X\to Z$ be a projective birational
contraction to a normal projective variety.
Let $(X,\mcF,\Delta,\mathbf M)$ be a log canonical
generalized foliated quadruple over $Z$, where
$\mcF$ has corank one.
Assume that there exists an effective $\mbQ$-divisor
$B_0\leq\Delta$ such that
$(X,B_0,\mathbf M)$ is generalized klt.
If $-(K_{\mcF}+\Delta+\mathbf M_X)$ is $f$-ample, then $X$ is of Fano type over $Z$.
\end{lemma}

\begin{proof}
Write
$L=K_{\mcF}+\Delta+\mathbf M_X$.
Choose a sufficiently small rational number $s>0$
such that $-L-sK_X$ is $f$-ample.
Since $f$ is birational, we may choose an ample
$\mbQ$-divisor $H_Z$ on $Z$ sufficiently positive
that $-sK_X+f^*H_Z$ is big.
Set
\[
A=-L-sK_X+f^*H_Z.
\]
Then $A$ is $f$-ample and
\[
K_{\mcF}+\Delta+\mathbf M_X+A
=-sK_X+f^*H_Z.
\]

The b-divisor $\overline A$ descends to $X$.
Adding it to the nef part therefore changes neither
the foliated discrepancies nor the ordinary
generalized discrepancies.
Thus
$(X,\mcF,\Delta,\mathbf M+\overline A)$
is log canonical, and
$(X,B_0,\mathbf M+\overline A)$ is generalized klt.

By \cite[Corollary~8.13]{CM}, we can run an MMP over
$Z$ for this generalized foliated quadruple which
ends with a good minimal model $X'$.
Over $Z$, this is a $(-K_X)$-MMP.
The ordinary generalized pairs remain generalized
klt by \cite[Theorem~8.10]{CM}.
In particular, $X'$ is klt.
Moreover, $X'$ is $\mbQ$-factorial and
$-K_{X'}$ is semiample over $Z$.
Write $f':X'\to Z$ for the induced morphism.

Choose an effective $\mbQ$-divisor $\Theta'$ such that
\[
(X',\Theta')\ \text{is klt},
\qquad
K_{X'}+\Theta'\sim_{\mbQ,Z}0.
\]
Such a divisor is obtained from a general member
of a sufficiently divisible multiple of $-K_{X'}$,
after adding the pullback of a sufficiently ample
divisor on $Z$.

Let $p:W\to X$ and $q:W\to X'$ be a common resolution.
Since $X\dashrightarrow X'$ is a $(-K_X)$-MMP,
\[
p^*(-K_X)=q^*(-K_{X'})+E
\]
for an effective $q$-exceptional divisor $E$.
Set
$\Theta=p_*(q^*\Theta'+E)$.
Then $\Theta\geq0$, and
\[
q^*(K_{X'}+\Theta')
=p^*K_X+E+q^*\Theta'.
\]
After pushing forward by $p$, we have
$K_X+\Theta\sim_{\mbQ,Z}0$.
Consequently,
$p^*(K_X+\Theta)-q^*(K_{X'}+\Theta')$
is $p$-exceptional and numerically trivial over $X$.
The negativity lemma, applied to this divisor
and its negative, implies
\[
p^*(K_X+\Theta)=q^*(K_{X'}+\Theta').
\]
Thus $(X,\Theta)$ is klt.

Finally, choose an effective $\mbQ$-Cartier divisor
$H$ such that $-H$ is $f$-ample.
Such a divisor exists because $f$ is birational:
one may add the pullback of a sufficiently ample
divisor on $Z$ to an $f$-anti-ample divisor.
For a sufficiently small rational number $\eta>0$,
the pair $(X,\Theta+\eta H)$ is klt and
$-(K_X+\Theta+\eta H)\sim_{\mbQ,Z}-\eta H$
is $f$-ample.
Hence $X$ is of Fano type over $Z$.
\end{proof}
\begin{theorem}\label{thm:fano-type-no-lc-centres}
Let $X$ be a $\mbQ$-factorial klt projective
variety, and let $f:X\to Z$ be a projective birational
contraction, where $Z$ is normal and quasi-projective.
Let $(X,\mcF,\Delta,\mathbf M)$ be a log canonical
generalized foliated quadruple over $Z$.
Assume that one of the following holds:

 \textup{(1)} The foliation $\mcF$ is algebraically integrable.

\textup{(2)} The variety $X$ is a projective threefold,
$\mcF$ has corank one, and there exists an effective
$\mbQ$-divisor $B_0\leq\Delta$ such that
$(X,B_0,\mathbf M)$ is generalized klt.

Assume moreover that $-(K_{\mcF}+\Delta+\mathbf M_X)$
is $f$-nef and that no lc centre of
$(X,\mcF,\Delta,\mathbf M)$ is contained in $\Ex(f)$.

Then $X$ is of Fano type over $Z$.
\end{theorem}

\begin{proof}
Write
$L=K_{\mcF}+\Delta+\mathbf M_X$,
and choose a Cartier divisor $D$ such that $-D$ is
$f$-ample.
Let $\mathfrak a\subset\mcO_X$ be the relative base
ideal of $D$, defined by
\[
\operatorname{Im}\bigl(
f^*f_*\mcO_X(D)\longrightarrow\mcO_X(D)
\bigr)
=\mathfrak a\otimes\mcO_X(D).
\]
The evaluation map is surjective outside $\Ex(f)$,
where $f$ is an isomorphism. Hence
$V(\mathfrak a)\subset\Ex(f)$.

Let $p:W\to X$ be the normalized blow-up of
$\mathfrak a$, and write
\[
\mathfrak a\mcO_W=\mcO_W(-E_W),
\qquad
P_W=p^*D-E_W.
\]
Then $E_W$ is effective.
Removing the fixed divisor from the pulled-back
evaluation map produces a surjection
\[
(f\circ p)^*f_*\mcO_X(D)
\longrightarrow\mcO_W(P_W).
\]
Thus $P_W$ is generated over $Z$, and in particular
is nef over $Z$.

Set
$B=p_*E_W$ and $\mathbf N=\overline{P_W}$.
Since $X$ is $\mbQ$-factorial, both $B$ and
$\mathbf N_X$ are $\mbQ$-Cartier.
Moreover,
$B\geq0$ and $\mathbf N_X=D-B$.
The morphism $p$ is an isomorphism outside
$V(\mathfrak a)$.
On this open set, $B=0$ and $\mathbf N$ descends
to $X$.
The generic point of every lc centre of
$(X,\mcF,\Delta,\mathbf M)$ lies outside $\Ex(f)$
and hence outside $V(\mathfrak a)$.
By Lemma~\ref{lem:nef-perturbation-lc-centres}, there
is a rational number $t>0$ such that
$(X,\mcF,\Delta+tB,\mathbf M+t\mathbf N)$
is log canonical.

Its foliated canonical divisor is
\[
\begin{aligned}
K_{\mcF}+\Delta+tB+\mathbf M_X+t\mathbf N_X
&=L+t(B+\mathbf N_X)\\
&=L+tD.
\end{aligned}
\]
Since $-L$ is $f$-nef and $-D$ is $f$-ample,
$-(L+tD)$ is $f$-ample.

If $\mcF$ is algebraically integrable, we apply
\cite[Theorem~2.4.2]{CHLMSSX25}
to the generalized foliated quadruple
$(X,\mcF,\Delta+tB,\mathbf M+t\mathbf N)$.
Since $X$ is klt, this shows that $X$ is of Fano
type over $Z$.

In the second case, decrease $t$ if necessary so that
$(X,B_0+tB,\mathbf M+t\mathbf N)$
is generalized klt.
Indeed, on a common log resolution on which both
nef parts descend, its boundary is the boundary
of $(X,B_0,\mathbf M)$ plus $t$ times a fixed divisor.
All coefficients of the original boundary are
strictly less than one, so the same holds for
sufficiently small $t>0$.
Since
$0\leq B_0+tB\leq\Delta+tB$,
Lemma~\ref{lem:corank-one-relative-fano} applies
and again shows that $X$ is of Fano type over $Z$.
\end{proof}

Taking $\mathbf M=0$ proves Theorem~\ref{intro:thm-c}.
We now deduce the existence of flops.

\begin{corollary}\label{thm:flops-no-lc-centres}
Let $X$ be a $\mbQ$-factorial klt projective variety,
and let $\mcF$ be a foliation with log canonical
singularities.
Assume that either $\mcF$ is algebraically integrable,
or $X$ is a projective threefold and $\mcF$ has
corank one.
Let $f:X\to Z$ be a $K_{\mcF}$-flopping contraction,
where $Z$ is normal and quasi-projective.
Assume that no lc centre of $\mcF$ is contained in
$\Ex(f)$.

Then $X$ is of Fano type over $Z$.
In particular, for every $\mbQ$-Cartier divisor $D$
such that $-D$ is $f$-ample, the $D$-flop exists.
\end{corollary}

\begin{proof}
Theorem~\ref{thm:fano-type-no-lc-centres}, applied with
$\Delta=0$ and $\mathbf M=0$, shows that $X$ is of
Fano type over $Z$.

Fix a $\mbQ$-Cartier divisor $D$ such that $-D$ is
$f$-ample, and choose a positive integer $n$ such
that $nD$ is Cartier.
By \cite[Corollary~1.3.1]{BCHM10}, applied over affine
open subsets of $Z$, the algebra
\[
\mathcal R
=\bigoplus_{j\geq0}f_*\mcO_X(jnD)
\]
is a finitely generated $\mcO_Z$-algebra.
Since $f$ is small and $X$ and $Z$ are normal,
\[
f_*\mcO_X(jnD)=\mcO_Z(jn f_*D)
\qquad(j\geq0).
\]
By \cite[Lemma~6.2]{KM98}, there is a small
projective birational morphism
\[
f^+:X^+
:=\operatorname{Proj}_Z\mathcal R
\longrightarrow Z,
\]
where $X^+$ is normal and the strict transform
$D^+$ of $D$ is $\mbQ$-Cartier and $f^+$-ample.
Thus $f^+$ is the required $D$-flop.
\end{proof}

\begin{remark}
Corollary~\ref{thm:flops-no-lc-centres} shows that,
under its assumptions on $X$ and $\mcF$, failure of
the existence of a $D$-flop forces $\Ex(f)$ to
contain an lc centre of $\mcF$.
In the examples of
Theorem~\ref{thm:corank-two-counterexample}, the
exceptional locus is precisely the lc centre $C_0$.
\end{remark}

\begin{remark}\label{flop-link}
Let $(X_1,\mcF_1,\D_1)$ and $(X_2,\mcF_2,\D_2)$
be two minimal models obtained by $(K_\mcF+\D)$-MMPs
from a log canonical foliated triple $(X,\mcF,\D)$
on a $\mbQ$-factorial klt projective variety $X$.
Assume that either $\mcF$ is algebraically integrable,
or $\dim X=3$ and $\mcF$ has corank one.
Then $X_1$ and $X_2$ are connected by a chain of
$(K_{\mcF_1}+\D_1)$-flops
(see \cite[Theorem~9.2]{CM} for corank-one foliations
on threefolds and \cite{CLW25} for algebraically
integrable ones).
Let $\alpha:X_1\dashrightarrow X_2$ be the induced
birational map.
An application of the negativity lemma shows that
$\Ex(\alpha)$ contains no lc centre of
$(X_1,\mcF_1,\D_1)$;
see Step~1 of the proof of \cite[Theorem~9.2]{CM}.

The flopping contractions constructed in these proofs
have exceptional loci containing no lc centres.
When $\D=0$, Corollary~\ref{thm:flops-no-lc-centres}
therefore applies to these contractions and explains
the existence of flops in this setting.
\end{remark}
\section{Counterexamples in higher corank}
\label{sec:corank-two-counterexample}

We realize the elliptic obstruction of \cite[Exercise~96]{Kol08}
and \cite[Example~7.7]{Fuj15} in arbitrary rank, while keeping
the exceptional locus a curve. For related rank-one
foliated examples, see~\cite[Theorem~5.2]{CMS26}.
All projective bundles below use the quotient convention. We first prove a lemma which will be used later.

\begin{lemma}\label{lem:toroidal-canonical}
Let
\(
\psi:(U,D_U)\longrightarrow(V,D_V)
\)
be a toroidal contraction between smooth varieties.
Then the foliation $\mcG$ induced by $\psi$ has canonical
singularities.
\end{lemma}

\begin{proof}
By \cite[Lemma~3.1]{ACSS}, the foliation $\mcG$ is
log canonical.
Let $\mu:U'\to U$ be a birational morphism with $U'$
smooth, and let $E$ be a prime $\mu$-exceptional divisor.
Write $\mcG'=\mu^{-1}\mcG$.

If $E$ is $\mcG'$-invariant, log canonicity implies
$a(E,\mcG)\geq0$.
Otherwise, $E$ dominates $V$, since every prime divisor
vertical over $V$ is $\mcG'$-invariant.

Since $U$ is smooth, $\psi$ is smooth over a dense open
subset of $V$.
Thus $\mcG$ is regular near the generic point of
$\mu(E)$, and hence $a(E,\mcG)\geq0$ also in this case.
Therefore $\mcG$ is canonical.
\end{proof}
\begin{theorem}\label{thm:corank-two-counterexample}
Let $C$ be a smooth projective curve of positive genus,
and let $r\geq1$ and $\ell\geq2$ be integers.
There exist a smooth projective $(r+\ell)$-fold $X$,
a smooth projective $\ell$-fold $B$, a normal projective
variety $Z$, and projective contractions
\[
\phi:X\longrightarrow B,\qquad f:X\longrightarrow Z
\]
with the following properties:
\begin{enumerate}
\item
The morphism $\phi$ is equidimensional and induces a
canonical algebraically integrable foliation $\mcF$
of rank $r$ and corank $\ell$ satisfying Property~$(*)$.
Its general fibre is a smooth rational projective variety.

\item
The morphism $f$ is small, $\rho(X/Z)=1$, and
$\Ex(f)=C_0$ is a smooth curve isomorphic to $C$.
Moreover, $K_{\mcF}$ is linearly trivial on a neighbourhood
of $C_0$, and $C_0$ is an lc centre of $\mcF$.

\item
The restriction $\phi|_{C_0}$ is an isomorphism onto
its image. In particular, $\phi$ does not factor
through $f$.

\item
For every $\mbQ$-Cartier divisor $D$ on $X$ such that
$-D$ is $f$-ample, the $D$-flop does not exist.
\end{enumerate}

\end{theorem}

\begin{proof}
\noindent\textbf{1. Construction of $X$ and $\phi$.}

Write $\gamma=g(C)\geq1$ and put $s=\ell-2$.
Choose a non-torsion line bundle $P\in\Pic^0(C)$
and a line bundle $L$ with $\deg L\geq2\gamma+1$.
Set
\[
L_0=L,\qquad
L_i=L\otimes P\quad(1\leq i\leq r),\qquad
L_{r+j}=L\quad(1\leq j\leq s),
\]
and put
\[
V=\bigoplus_{i=0}^rL_i,\qquad
\mathcal V=\bigoplus_{i=0}^{r+s}L_i,
\qquad M=\bigotimes_{i=0}^rL_i.
\]
For $1\leq j\leq s$, let
\[
T_j=\mbP_C(\mcO_C\oplus L),\qquad
T=T_1\times_C\cdots\times_C T_s,
\]
with the convention $T=C$ when $s=0$.
Write $\tau:T\to C$ for the projection.
We start with the smooth projective varieties
\[
\overline X=\mbP_C(\mcO_C\oplus V)\times_C T,
\qquad B=\mbP_C(\mcO_C\oplus M)\times_C T.
\]
Let $\bar q:\overline X\to C$ be the projection,
and let $\mathcal A$ be the pullback of
$\mcO_{\mbP_C(\mcO_C\oplus V)}(1)$ to $\overline X$.
Denote the components of the tautological quotient
\[
\bar q^*(\mcO_C\oplus L_0\oplus\cdots\oplus L_r)
\longrightarrow\mathcal A
\]
by $\lambda,x_0,\ldots,x_r$. Thus $\lambda$ is a section of
$\mathcal A$, while each $x_i$ is a homomorphism
$\bar q^*L_i\to\mathcal A$.
Since $M=L_0\otimes\cdots\otimes L_r$, these maps determine
a homomorphism
\[
\bar q^*(\mcO_C\oplus M)
\xrightarrow{\;(\lambda^{r+1},\,x_0\cdots x_r)\;}
\mathcal A^{r+1}.
\]
Where its two components do not vanish simultaneously,
this is a quotient onto a line bundle and defines a
morphism to $\mbP_C(\mcO_C\oplus M)$.
Together with the projection to $T$, it defines a rational
map over $T$
\[
\overline\phi:\overline X\dashrightarrow B.
\]
After trivializing the $L_i$, write $[\lambda:x_0:\cdots:x_r]$
for the homogeneous coordinates on the first projective
factor and $[\lambda_j:x_{r+j}]$ for those on $T_j$.
Then
\begin{equation}\label{eq:ce-rational-completion}
\begin{aligned}
\overline\phi\bigl([\lambda:x_0:\cdots:x_r],
([\lambda_j:x_{r+j}])_{j=1}^s\bigr)
={}&\bigl([\lambda^{r+1}:x_0\cdots x_r],
([\lambda_j:x_{r+j}])_{j=1}^s\bigr).
\end{aligned}
\end{equation}
Its indeterminacy locus is
\[
\bigcup_{i=0}^r\{\lambda=x_i=0\}.
\]
In particular, $\overline\phi$ is a morphism on
$\{\lambda\ne0\}$.

Let $H_\infty=\{\lambda=0\}$ and $H_i=\{x_i=0\}$ on
$\overline X$, for $0\leq i\leq r$.
These divisors have simple normal crossings.
The base ideal of $\overline\phi$ is
\[
\mathcal I
=
\mcO_{\overline X}\bigl(-(r+1)H_\infty\bigr)
+
\mcO_{\overline X}\Bigl(-\sum_{i=0}^rH_i\Bigr)
\subset\mcO_{\overline X},
\]
which is locally generated by $\lambda^{r+1}$ and
$x_0\cdots x_r$.

By \cite[Theorem~2]{Gow05}, we may principalize $\mathcal I$
by successively blowing up intersections of strict transforms
of these coordinate divisors and exceptional divisors.
Since $\mathcal I$ is pulled back from the first projective
bundle, we choose the centres to be pulled back from that
bundle as well.
Write
\(
\beta:X\longrightarrow\overline X
\)
for the composite of these blow-ups, and put $q=\bar q\circ\beta$.
Let $\eta:X\to T$ be the induced projection.
Each centre is smooth, so $X$ is smooth and projective.
Moreover, the centres lie over $H_\infty$, so $\beta$ is an
isomorphism over $\{\lambda\ne0\}$.
The reduced total transform of the full coordinate boundary,
including the divisors $\{\lambda_j=0\}$ and
$\{x_{r+j}=0\}$, still has simple normal crossings.

Write $\mathcal I\mcO_X=\mcO_X(-E)$, where $E$ is an effective
Cartier divisor. After removing this common vanishing divisor,
the pullbacks of $\lambda^{r+1}$ and $x_0\cdots x_r$ define a
surjection
\[
q^*(\mcO_C\oplus M)\longrightarrow
\beta^*\mathcal A^{r+1}\otimes\mcO_X(-E).
\]
Together with $\eta$, this quotient defines a morphism
\(
\phi:X\longrightarrow B
\)
over $T$, extending $\overline\phi\circ\beta$.
Thus we have constructed smooth projective varieties with
\[
\dim X=r+\ell,\qquad \dim B=\ell.
\]

For later use, we describe the construction locally over $C$.
On an open set $U\subset C$ trivializing all the $L_i$, we have
\[
\overline X|_U\simeq U\times Q,
\qquad Q=\mbP^{r+1}\times(\mbP^1)^s.
\]
Every blow-up centre is the product of $U$ and
$(\mbP^1)^s$ with a coordinate boundary stratum in the
first factor or one of its successive blow-ups.
Let $Y_*$ be the resulting smooth projective modification
of $\mbP^{r+1}$, with morphisms
\[
b_*:Y_*\longrightarrow\mbP^{r+1},
\qquad g_*:Y_*\longrightarrow\mbP^1.
\]
Put
\[
Y=Y_*\times(\mbP^1)^s,\qquad
b=b_*\times\operatorname{id}:Y\to Q,\qquad
g=g_*\times\operatorname{id}:Y\to(\mbP^1)^{s+1}.
\]
Then
\[
X|_U\simeq U\times Y,\qquad
\beta|_{X|_U}=\operatorname{id}_U\times b,\qquad
\phi|_{X|_U}=\operatorname{id}_U\times g.
\]
Here $b_*$ is an isomorphism over $\{\lambda\ne0\}$,
and $g_*$ extends the pencil
$[\lambda:x_0:\cdots:x_r]\mapsto
[\lambda^{r+1}:x_0\cdots x_r]$.
Since coordinate rescalings preserve every blow-up centre,
they lift to automorphisms of $Y$.
Fix a closed point $c\in U$. The morphisms above and their
restrictions to the fibres over $c$ fit into the following
commutative diagram:
\begin{equation}\label{eq:ce-construction-diagram}
\begin{tikzcd}[column sep=large, row sep=large]
Y \arrow[r, hook] \arrow[d, "b"']
  \arrow[rrrd, out=50, in=130, "g"]
& X \arrow[d, "\beta"] \arrow[dr, "\phi"]
& & \\
Q \arrow[r, hook]
& \overline X \arrow[r, dashed, "\overline\phi"']
  \arrow[dr, "\bar q"']
& B \arrow[d, "\rho"]
& (\mbP^1)^{s+1} \arrow[l, hook] \arrow[d] \\
& & C
& \{c\} \arrow[l, hook]
\end{tikzcd}
\end{equation}
Here $\rho:B\to C$ is the natural projection, and the
hooked arrows are the natural inclusions. In particular,
\[
q=\bar q\circ\beta=\rho\circ\phi.
\]
The open set on which $\lambda$ and all the $\lambda_j$
are nonzero is unchanged by the blow-ups. It shows
\[
X_0\simeq\operatorname{Tot}_C(\mathcal V^\vee)\subset X.
\]
Write $p=q|_{X_0}$ and let $C_0\subset X_0$ be its zero
section. Normalize $\lambda=\lambda_1=\cdots=\lambda_s=1$
and denote the resulting affine fibre coordinates by
$x_0,\ldots,x_{r+s}$.
Then $\phi$ restricts to
\[
\phi_0:X_0\longrightarrow
B_0:=\operatorname{Tot}_C
\left(M^{-1}\oplus(L^{-1})^{\oplus s}\right),\]
\[
(c,x_0,\ldots,x_{r+s})
\longmapsto(c,x_0\cdots x_r,x_{r+1},\ldots,x_{r+s}).
\]

Thus $\phi|_{C_0}$ maps $C_0$ isomorphically onto the zero
section of $B_0$.

Every fibre of $g_*$ is an effective Cartier divisor in the
smooth $(r+1)$-fold $Y_*$, and hence is pure of dimension $r$.
Its generic fibre contains the hypersurface
$x_0\cdots x_r=t$ in $\mbA^{r+1}$ as a dense open subset.
Over the generic point of $\mbP^1$, this hypersurface is
isomorphic to $(\mathbb G_m)^r$, so the generic fibre is
geometrically integral. It follows that $\phi$ is equidimensional
and, by Stein factorization over the normal base $B$, has
connected fibres. Thus $\phi$ is a projective contraction.

\smallskip
\noindent\textbf{2. Construction of the small contraction $f$ and the divisor $D$.}

We construct a globally generated line bundle $\mathcal H$
on $X$ whose associated morphism contracts exactly $C_0$.
We first define $\mathcal H$ using an effective divisor
supported on $X\setminus X_0$, and then describe its
sections using the local product structure over $C$.

Write the sequence of blow-ups defining $\beta$ as
\[
X=X^{(N)}\xrightarrow{\beta_N}X^{(N-1)}
\longrightarrow\cdots
\xrightarrow{\beta_1}X^{(0)}=\overline X.
\]
Let $q_j:X^{(j)}\to C$ be the projection,
let $E_j$ be the exceptional divisor of $\beta_j$,
and let $\beta^{(j)}:X^{(j)}\to\overline X$ be
the composite morphism.
Set
\[
\overline H_\infty=H_\infty+\sum_{j=1}^s\{\lambda_j=0\}
\quad\text{on }\overline X.
\]

We construct effective Cartier divisors $F_j$ on
$X^{(j)}$ such that $F_j$ is $q_j$-ample and
\[
\operatorname{Supp}F_j
=(\beta^{(j)})^{-1}(\overline H_\infty).
\]
Start with $F_0=\overline H_\infty$. On every fibre
$Q=\mbP^{r+1}\times(\mbP^1)^s$, its associated line
bundle is $\mcO_Q(1,1,\ldots,1)$. Thus $F_0$ is
relatively very ample over $C$.
Suppose that $F_{j-1}$ has been constructed.
Since $\mcO_{X^{(j)}}(-E_j)$ is $\beta_j$-ample
and $F_{j-1}$ is $q_{j-1}$-ample, the divisor
\[
F_j=k_j\beta_j^*F_{j-1}-E_j
\]
is $q_j$-ample for all sufficiently large integers $k_j$.
Choose such a $k_j$ with $k_j\geq2$.

Since the centre of $\beta_j$ lies in
$\operatorname{Supp}F_{j-1}$ and $k_j\geq2$,
$F_j$ is effective and
\[
\operatorname{Supp}F_j
=\beta_j^{-1}(\operatorname{Supp}F_{j-1})
=(\beta^{(j)})^{-1}(\overline H_\infty).
\]

Choose a positive integer $m$ such that
$\mcO_X(mF_N)$ is relatively very ample over $C$,
and set
\[
F_X=mF_N,
\qquad
\mathcal H=\mcO_X(F_X).
\]
Let $s_0$ be the canonical section of $\mathcal H$.
Since all the blow-ups are supported over
$\overline H_\infty$, we have
\[
\operatorname{Supp}F_X=X\setminus X_0,
\qquad
\{s_0\ne0\}=X_0.
\]

We now describe $\mathcal H$ locally over $C$.
On an open set $U\subset C$ trivializing all the $L_i$,
the blow-ups defining $X$ are products with the fixed
sequence defining $Y$.
The divisor construction above is compatible with
these product identifications.
Consequently, under
\[
X|_U\simeq U\times Y,
\]
the divisor $F_X$ is the pullback of a fixed effective
very ample divisor $F_Y$ on $Y$.
Writing
\[
H_{\infty,Q}=\{\lambda=0\}+\sum_{j=1}^s\{\lambda_j=0\}
\quad\text{on }Q,
\]
we have
\[
\operatorname{Supp}F_Y=b^{-1}(H_{\infty,Q}).
\]

Let $s_Y$ be the canonical section of $\mcO_Y(F_Y)$.
Since
\(
Y\setminus\operatorname{Supp}F_Y\simeq\mbA^{r+s+1},
\)
division by $s_Y$ identifies $H^0(Y,\mcO_Y(F_Y))$ with a
finite-dimensional subspace
\(
W\subset\mbC[x_0,\ldots,x_{r+s}].
\)
The divisor $F_Y$ is invariant under independent rescaling
of the coordinates, so $W$ is preserved by these rescalings.
By the weight decomposition for the torus action,
$W$ is a direct sum of monomial weight spaces.

Consequently, there is a finite set
$\Lambda\subset\mbZ_{\geq0}^{r+s+1}$ such that
\[
W=\bigoplus_{\mathbf a\in\Lambda}\mbC x^{\mathbf a}.
\]
Since $s_Y/s_Y=1$, we have $\mathbf0\in\Lambda$.
For each $\mathbf a\in\Lambda$, let
\[
t_{\mathbf a}=s_Yx^{\mathbf a}
\in H^0(Y,\mcO_Y(F_Y)).
\]
Here $x^{\mathbf a}$ is a regular function on the affine
open subset $\mbA^{r+s+1}$, whereas $t_{\mathbf a}$ extends
to a section on all of $Y$.
The sections $t_{\mathbf a}$ form a basis of
$H^0(Y,\mcO_Y(F_Y))$ and hence define a closed immersion
\(
\iota_Y:Y\longrightarrow\mbP^{|\Lambda|-1}.
\)
Let $o\in\mbA^{r+s+1}\subset Y$ be the origin.
With the coordinate indexed by $\mathbf0$ placed first,
we have $\iota_Y(o)=[1:0:\cdots:0]$.
Since $\iota_Y$ is a closed immersion, the common zero locus
of the sections $t_{\mathbf a}$ with $\mathbf a\ne\mathbf0$
is exactly $\{o\}$.

Under the local product identification $X|_U\simeq U\times Y$,
the section $s_0$ corresponds to the pullback of $s_Y$.
We use the monomial basis above to compute $q_*\mathcal H$.

For $\mathbf a=(a_0,\ldots,a_{r+s})\in\Lambda$, define
\[
A_{\mathbf a}=\bigotimes_{i=0}^{r+s}L_i^{a_i}.
\]
\begin{claim}\label{claim:ce-pushforward}
We have
\[
q_*\mathcal H
\simeq\bigoplus_{\mathbf a\in\Lambda}A_{\mathbf a}.
\]
\end{claim}

\begin{proof}[Proof of the claim]
We determine $q_*\mathcal H$ by computing its transition
functions. On an open set $U\subset C$ trivializing the
$L_i$, the sections
\[
t_{\mathbf a,U}=s_0x_U^{\mathbf a},
\qquad \mathbf a\in\Lambda,
\]
form an $\mcO_U$-basis of $(q_*\mathcal H)|_U$.
Suppose that the local frames of $L_i$ on two such open
sets satisfy
\[
e_{i,U'}=g_i e_{i,U}.
\]
The affine fibre coordinates on $\operatorname{Tot}_C(\mathcal V^\vee)$
then satisfy $x_{i,U'}=g_i x_{i,U}$. Since $s_0$ is a global
section, we have
\[
t_{\mathbf a,U'}
=
\left(\prod_{i=0}^{r+s} g_i^{a_i}\right)t_{\mathbf a,U}.
\]
These are precisely the transition functions of
$A_{\mathbf a}$. Therefore
\[
q_*\mathcal H
\simeq\bigoplus_{\mathbf a\in\Lambda}A_{\mathbf a}.
\]
\end{proof}

For $\mathbf a\ne\mathbf0$, we have
\[
\deg A_{\mathbf a}
=\left(\sum_{i=0}^{r+s} a_i\right)\deg L\geq2\gamma+1.
\]
Thus $A_{\mathbf a}$ is very ample and globally generated.
The remaining summand is
$A_{\mathbf0}=\mcO_C$, which is also globally generated.

The local product description and global generation of
$q_*\mathcal H$ imply that the restriction map
\[
H^0(X,\mathcal H)
=\bigoplus_{\mathbf a\in\Lambda}H^0(C,A_{\mathbf a})
\longrightarrow H^0(X_c,\mathcal H|_{X_c})
\]
is surjective for every $c\in C$.
The line bundle $\mathcal H|_{X_c}$ is very ample.
It follows that $\mathcal H$ is globally generated and that
the associated morphism
\[
h:X\longrightarrow\mbP\bigl(H^0(X,\mathcal H)\bigr)
\]
restricts to a closed immersion on every fibre of $q$.

\begin{claim}\label{claim:ce-fibres}
The morphism $h$ contracts $C_0$ to a point, and
\[
h^{-1}(h(x))=\{x\}
\qquad\text{for every }x\in X\setminus C_0.
\]
\end{claim}

\begin{proof}[Proof of the claim]
The summand $H^0(C,A_{\mathbf0})=\mbC$ is generated by $s_0$,
which is nowhere zero on $C_0$.
All sections belonging to the other summands vanish on $C_0$,
because their local expressions are multiples of
$s_0x^{\mathbf a}$ with $\mathbf a\ne\mathbf0$.
Hence $h$ maps $C_0$ to the point $[1:0:\cdots:0]$.

Let $x\in X\setminus C_0$ and put $c=q(x)$.
Choose a trivializing open neighbourhood $U$ of $c$.
The description of the common zero locus of the
$t_{\mathbf a}$ on $Y$ shows that
\(
t_{\mathbf a,U}(x)\ne0
\)
for some $\mathbf a\ne\mathbf0$.
Choose a basis
$\sigma_0,\ldots,\sigma_{N_{\mathbf a}}$ of
$H^0(C,A_{\mathbf a})$, and write
$\sigma_j=f_j e_{\mathbf a,U}$ in the local frame
$e_{\mathbf a,U}=\bigotimes_i e_{i,U}^{a_i}$.
The corresponding sections of $\mathcal H$ are locally
$f_jt_{\mathbf a,U}$.
Thus the coordinates of $h(x)$ in this summand, considered
up to a common scalar, are
\(
[f_0(c):\cdots:f_{N_{\mathbf a}}(c)].
\)
This is the image of $c$ under the closed immersion defined
by $|A_{\mathbf a}|$.

If $h(x')=h(x)$, the same coordinate block is nonzero at $x'$,
and the preceding calculation shows $q(x')=q(x)$.
Since $h$ embeds the fibre $X_c$, we obtain $x'=x$.
Consequently, $h$ contracts $C_0$ to a point, and
\(
h^{-1}(h(x))=\{x\}\)
for every \(x\in X\setminus C_0\).
\end{proof}

Let
\(
X\xrightarrow{\,f\,}Z\xrightarrow{\,\nu\,}h(X)
\)
be the Stein factorization.
Then $\nu$ is finite, $Z$ is normal and projective,
and $f$ is a projective birational contraction with
$f_*\mcO_X=\mcO_Z$.

The description of the fibres of $h$ implies
$f(C_0)=\{z_0\}$ and
\[
\bigl(f^{-1}(z_0)\bigr)_{\mathrm{red}}=C_0.
\]
By Zariski's main theorem, $f$ is an isomorphism over
$Z\setminus\{z_0\}$.
Thus
\[
\operatorname{Exc}(f)=C_0.
\]
Since $\operatorname{codim}_X C_0=r+\ell-1\geq2$, the contraction
$f$ is small.
Furthermore, $\phi$ cannot factor through $f$, because
$\phi|_{C_0}$ is nonconstant.

Let $U_0\subset h(X)$ be the intersection with the standard
affine chart on which the coordinate corresponding to $s_0$
is nonzero, and set
\[
Z_0=\nu^{-1}(U_0).
\]
The variety $U_0$ is affine, and $\nu$ is finite, so $Z_0$
is affine. Moreover,
\[
f^{-1}(Z_0)=h^{-1}(U_0)=\{s_0\ne0\}=X_0.
\]
Using $f_*\mcO_X=\mcO_Z$ and
$p_*\mcO_{X_0}=\operatorname{Sym}^\bullet\mathcal V$, we obtain
\[
Z_0=\Spec R,\qquad
R=\Gamma(X_0,\mcO_{X_0})
=\bigoplus_{k\geq0}H^0(C,\operatorname{Sym}^k\mathcal V).
\]
In particular, $R$ is a finitely generated normal
$\mbC$-algebra. Denote the restriction of $f$ by
\[
f_0:X_0\longrightarrow Z_0.
\]

Finally, let
\[
D_0=\{x_0=0\}
=\operatorname{Tot}_C\left(\bigoplus_{i=1}^{r+s}L_i^{-1}\right)
\subset X_0,
\]
and let $D$ be its closure in $X$.
Since $X$ is smooth, $D$ is an effective Cartier divisor.

\begin{claim}\label{claim:ce-relative-ample}
The divisor $-D$ is $f$-ample, and $\rho(X/Z)=1$.
\end{claim}

\begin{proof}[Proof of the claim]
The projection of the tautological section of $p^*\mathcal V^\vee$
onto its summand $p^*L_0^{-1}=p^*L^{-1}$ vanishes precisely
along $D_0$, with multiplicity one. Therefore
\[
\mcO_{X_0}(D_0)\simeq p^*L^{-1},
\qquad
\mcO_X(-D)|_{C_0}\simeq L.
\]
Since $C_0$ is the only positive-dimensional reduced fibre
of $f$ and $L$ is ample, the fibrewise criterion for
relative ampleness shows that $-D$ is $f$-ample.

Every curve contracted by $f$ is supported on $C_0$,
and $(-D)\cdot C_0=\deg L>0$. Hence
\[
N_1(X/Z)=\mbR[C_0],
\qquad
\rho(X/Z)=1.
\]
\end{proof}

\smallskip
\noindent\textbf{3. The foliation and its singularities.}
On the smooth projective variety $X$ just constructed, let
$\mcF$ be the foliation induced by $\phi$.

View $B$ as $\mbP_T(\mcO_T\oplus\tau^*M)$.
Let $\Sigma_0,\Sigma_\infty\subset B$ be the sections
corresponding to the natural quotients
\[
\mcO_T\oplus\tau^*M\twoheadrightarrow\mcO_T,
\qquad
\mcO_T\oplus\tau^*M\twoheadrightarrow\tau^*M,
\]
respectively. Thus
$B\setminus\Sigma_\infty=\operatorname{Tot}_T(\tau^*M^{-1})$,
and $\Sigma_0$ is its zero section.
Set
\[
\Sigma=\Sigma_0+\Sigma_\infty,
\qquad
G=(\phi^*\Sigma)_{\mathrm{red}}.
\] The support of $\phi^*\Sigma$ is a union of components of
the transformed coordinate boundary. The blow-ups preserve
simple normal crossings, and the construction is locally
a product over $T$. Hence $G$ has simple normal crossings
relative to $T$.

\begin{claim}\label{claim:ce-canonical}
The foliation $\mcF$ has canonical singularities, and every
component of $G$ is $\mcF$-invariant.
\end{claim}

\begin{proof}[Proof of the claim]
Fix $x\in G$. Choose local analytic coordinates
$t_1,\ldots,t_{\ell-1}$ on $T$ near $\eta(x)$,
and let $u$ be a local equation of the component of
$\Sigma$ containing $\phi(x)$.
Since $G$ has simple normal crossings relative to $T$,
there are local analytic coordinates
$(t_1,\ldots,t_{\ell-1},z_1,\ldots,z_{r+1})$ near $x$
such that
\[
G=\{z_1\cdots z_k=0\},\qquad
\phi^*u=\varepsilon z_1^{a_1}\cdots z_k^{a_k},
\]
where $\varepsilon$ is a nowhere-vanishing holomorphic
function and $a_1,\ldots,a_k$ are positive integers.
Replacing $z_1$ by $\varepsilon^{1/a_1}z_1$, after
choosing a local analytic root, shows
\[
\phi(t_1,\ldots,t_{\ell-1},z_1,\ldots,z_{r+1})
=
\bigl(t_1,\ldots,t_{\ell-1},z_1^{a_1}\cdots z_k^{a_k}\bigr).
\]
Thus $\phi:(X,G)\to(B,\Sigma)$ is toroidal near $G$.

It remains to consider $X\setminus G$.
The coordinate rescaling
$x_0\mapsto a x_0$, with $a\in\mbC^*$, lifts to $Y_*$ and
satisfies
\(
g_*(a\cdot y)=a\,g_*(y)\)
on $g_*^{-1}(\mathbb G_m)$.

Its infinitesimal generator $w$ therefore satisfies
$w(g_*)=g_*\ne0$ on this open set.
Hence $g_*$ is smooth over $\mathbb G_m$.
Since $\phi$ is locally the product of $g_*$ with the identity
on $T$, it follows that $\phi$ is smooth on $X\setminus G$.

Consequently,
\(
\phi:(X,G)\longrightarrow(B,\Sigma)
\)
is a toroidal contraction.
Since $X$ and $B$ are smooth,
Lemma~\ref{lem:toroidal-canonical} implies that $\mcF$
has canonical singularities.
Every component of $G$ is vertical over $B$ and hence
$\mcF$-invariant.
\end{proof}

The general fibre of $\phi$ is smooth and projective.
By the description of the generic fibre in Step~1,
it contains $(\mathbb G_m)^r$ as a dense open subset.
It is therefore rational.

\begin{claim}\label{claim:ce-property-star}
The morphism $\phi$ satisfies Property~$(*)$ with respect
to the divisors $G$ and $\Sigma$.
\end{claim}

\begin{proof}[Proof of the claim]
We check Property~$(*)$ directly.
Let $b\in B$, and let $\Sigma'\geq\Sigma$ be a reduced divisor
such that $(B,\Sigma')$ is log smooth near $b$.
If $b\notin\Sigma$, smoothness of $\phi$ implies that
$G+\phi^*(\Sigma'-\Sigma)$ has simple normal crossings near
$\phi^{-1}(b)$.
If $b\in\Sigma$, use the coordinates
$(t_1,\ldots,t_{\ell-1},u)$ above, with $\Sigma=\{u=0\}$.
Let $h_1,\ldots,h_a$ be local equations of the additional
components of $\Sigma'$ through $b$.
Since $(B,\Sigma')$ is log smooth, their differentials
in the $t$-directions are linearly independent at $b$.
Their pullbacks have equations
\[
h_j(t_1,\ldots,t_{\ell-1},z_1^{a_1}\cdots z_k^{a_k})=0.
\]
On every stratum of $G$ over $b$, their differentials
in the $t$-directions remain linearly independent.
Thus $(X,G+\phi^*(\Sigma'-\Sigma))$ is log smooth near
$\phi^{-1}(b)$, proving Property~$(*)$.
\end{proof}

\begin{claim}\label{claim:ce-trivial-canonical}
We have
\[
T_{\mcF}|_{X_0}\simeq\mcO_{X_0}^{\oplus r},
\qquad
K_{\mcF}|_{X_0}\sim0.
\]
In particular, $K_{\mcF}\equiv_f0$.
\end{claim}

\begin{proof}[Proof of the claim]
We first describe $\mcF$ on the neighbourhood $X_0$ of $C_0$.
The local vector fields $x_i\partial/\partial x_i$ are
unchanged under changes of trivializations of the $L_i$,
and hence define global vector fields on $X_0$.
Consequently, the following are globally defined commuting
vector fields on $X_0$:
\begin{equation}\label{eq:ce-vector-fields}
v_i=x_i\frac{\partial}{\partial x_i}
       -x_0\frac{\partial}{\partial x_0},
\qquad 1\leq i\leq r.
\end{equation}
They form a basis of $T_{\mcF}|_{X_0}$ as an
$\mcO_{X_0}$-module. Indeed, a local vector field in
$\ker d\phi_0$ annihilates pullbacks of local functions on $C$,
as well as the coordinates $x_{r+1},\ldots,x_{r+s}$,
so it has the form
$\sum_{i=0}^r b_i\partial/\partial x_i$, with
\[
\sum_{i=0}^r b_i\prod_{\substack{0\leq j\leq r\\j\ne i}}x_j=0.
\]
Reducing this identity modulo $x_i$ shows that $b_i$ is divisible
by $x_i$. Write $b_i=x_ic_i$. The identity then implies
$\sum_{i=0}^r c_i=0$, and the vector field equals
$\sum_{i=1}^r c_iv_i$. The $v_i$ are also independent as
sections of $T_{X_0}$, proving that
\[
T_{\mcF}|_{X_0}\simeq\mcO_{X_0}^{\oplus r},
\qquad K_{\mcF}|_{X_0}\sim0.
\]
In particular, $K_{\mcF}$ is linearly trivial near $C_0$ and
$K_{\mcF}\equiv_f0$.
\end{proof}

\begin{claim}\label{claim:ce-lc-centre}
The curve $C_0$ is an lc centre of $\mcF$.
\end{claim}

\begin{proof}[Proof of the claim]
To verify that $C_0$ is an lc centre, let
$\mu:\widehat X=\operatorname{Bl}_{C_0}X\to X$ and let $E$
be its exceptional divisor. This can be computed entirely
inside $X_0$. In the chart
\[
x_0=z,\qquad x_j=zy_j\quad(1\leq j\leq r+s),
\]
the lifts of the fields in \eqref{eq:ce-vector-fields} are
\[
\widehat v_i=-z\frac{\partial}{\partial z}
 +\sum_{j=1}^{r+s}(1+\delta_{ij})y_j\frac{\partial}{\partial y_j}.
\]
They preserve the ideal $(z)$ of $E$. At the generic point
of $E$, the minor of their tangential coefficient matrix
in the $y_1,\ldots,y_r$ directions has determinant
\[
(r+1)y_1\cdots y_r\ne0.
\]
Thus they generate the pulled-back foliation near that generic
point without any further saturation, and their wedge has
neither a zero nor a pole along $E$. It follows that $E$ is
invariant and
\(
a(E,\mcF)=0.
\)
Since $\mcF$ is canonical and $E$ is invariant, $E$ is an
lc place with centre $C_0$.
\end{proof}

\smallskip
\noindent\textbf{4. Non-existence of flops.}
Let $D'$ be any $\mbQ$-Cartier divisor on $X$ such that
$-D'$ is $f$-ample. Replacing $D'$ by a positive integral
multiple does not change the existence of its flop, so
we may assume that $D'$ is Cartier.
Write $D'_0=D'|_{X_0}$.
We prove the assertion on the affine open set
$Z_0\subset Z$, whose inverse image is $X_0$.

Since $X_0$ is the total space of a vector bundle on
the smooth curve $C$, pullback induces an isomorphism
\[
p^*:\Pic(C)\xrightarrow{\sim}\Pic(X_0).
\]
Thus $\mcO_{X_0}(D'_0)\simeq p^*\mathcal N$ for a line
bundle $\mathcal N$ on $C$.
Since $-D'$ is $f$-ample, we have $\deg\mathcal N<0$.
Put
\[
d=\deg L,\qquad e=-\deg\mathcal N>0,
\qquad Q_i=\mathcal N^d\otimes L_i^e\quad(i=0,1).
\]
The line bundles $Q_0,Q_1$ have degree zero, and
\[
Q_1\otimes Q_0^{-1}=P^e.
\]
Since $P$ is non-torsion, at least one of $Q_0,Q_1$
is non-torsion. Fix such an index $i$.

For an integer $k\geq1$, consider the Veronese algebra
\begin{equation}\label{eq:ce-flop-algebra}
\begin{aligned}
A^{(k)}
&=\bigoplus_{j\geq0}H^0(X_0,\mcO_{X_0}(jkD'_0))\\
&=\bigoplus_{\substack{m\geq0,\ k\mid m\\
                       \mathbf a\in\mbZ_{\geq0}^{r+s+1}}}
H^0\left(C,\mathcal N^m\otimes
                 \bigotimes_{j=0}^{r+s}L_j^{a_j}\right).
\end{aligned}
\end{equation}
The split projection $\mathcal V\twoheadrightarrow L_i$ induces
a surjective homomorphism of graded $\mbC$-algebras
\[
A^{(k)}\twoheadrightarrow B_i^{(k)}
:=\bigoplus_{\substack{m,n\geq0\\k\mid m}}
H^0(C,\mathcal N^m\otimes L_i^n).
\]
Explicitly, this homomorphism discards all summands in
which $a_j>0$ for some $j\ne i$.
It is therefore enough to show that $B_i^{(k)}$ is not
finitely generated.

For a bidegree $(m,n)$, put
\[
w=dn-em=\deg(\mathcal N^m\otimes L_i^n).
\]
A nonzero summand of $B_i^{(k)}$ must have $w\geq0$.
If $w=0$ and $m>0$, then
\[
(\mathcal N^m\otimes L_i^n)^d=Q_i^m.
\]
The right-hand side is non-torsion, so
$\mathcal N^m\otimes L_i^n$ is a nontrivial line bundle
of degree zero and has no nonzero section.
If $w=0$ and $m=0$, then $n=0$.
Consequently, every nonconstant nonzero bihomogeneous
element of $B_i^{(k)}$ has $w>0$.

Suppose that $B_i^{(k)}$ were finitely generated.
Taking homogeneous components, we could choose finitely
many bihomogeneous generators.
There would then be a constant $M_k$ such that
\[
m\leq M_k w
\]
for each generator, and hence for every nonzero
bihomogeneous component, since both $m$ and $w$ are
additive under multiplication.
For each integer $j\geq1$, however, take
\[
m=kdj,\qquad n=kej+1.
\]
Then $k\mid m$, $w=d$, and the corresponding component is
\[
H^0(C,L_i\otimes Q_i^{kj}).
\]
Since $d\geq2\gamma+1$, Riemann--Roch implies
\[
h^0(C,L_i\otimes Q_i^{kj})=d+1-\gamma>0.
\]
Thus there are nonzero components with $w=d$ and
arbitrarily large $m$, a contradiction.
It follows that neither $B_i^{(k)}$ nor $A^{(k)}$ is
finitely generated over $\mbC$ for any $k\geq1$.
Since $R=\Gamma(X_0,\mcO_{X_0})$ is finitely generated
over $\mbC$, no $A^{(k)}$ is finitely generated over $R$.

Now suppose that a $D'$-flop $X\dashrightarrow X^+$ over
$Z$ existed, and write $f^+:X^+\to Z$ for the resulting
morphism. Restricting to $Z_0$ gets
$X_0\dashrightarrow X_0^+$, where
$X_0^+=(f^+)^{-1}(Z_0)$.
Set $f_0^+=f^+|_{X_0^+}:X_0^+\to Z_0$.
Choose $k>0$ such that $k(D'_0)^+$ is Cartier and
relatively ample.
Normality and the identification in codimension one
imply an isomorphism of graded $\mcO_{Z_0}$-algebras
\[
\bigoplus_{j\geq0}(f_0)_*\mcO_{X_0}(jkD'_0)
\simeq
\bigoplus_{j\geq0}(f_0^+)_*
\mcO_{X_0^+}(jk(D'_0)^+).
\]
The right-hand algebra is finitely generated by relative
ampleness. Taking global sections over the affine variety
$Z_0$ would therefore make $A^{(k)}$ finitely generated
over $R$, a contradiction. Hence the $D'$-flop does not
exist.
\end{proof}

\appendix
\section{Non-unique minimal models for foliated threefolds}\label{nonisoMM}

By \cite[Theorem~1.1]{CMS26}, if $X$ is normal, projective and $\mathbb{Q}$-factorial and $\mathcal F$ is a canonical rank-one foliation on $X$ with $K_{\mathcal F}$ pseudo-effective, then any two outputs of the $K_{\mathcal F}$-MMP starting from $X$ are isomorphic. Corank one foliations behave rather differently in this regard. Here we construct an example of a canonical corank one foliation on a threefold admitting two non-isomorphic minimal models, both obtained by running the MMP from the same foliated threefold. \\

Let $\sigma:B\to \mbP^2$ be the blow up of $\mbP^2$ at a point, $H:=\sigma^*\mcO_{\mbP^2}(1)$, $E :=\Ex \sigma$, $L:=-K_B=3H-E$. Let $\mcE:=\mcO_B\oplus\mcO_B(L)$, set $Y^+:=\mbP_B(\mcE)$, let $\pi:Y^+\to B$ be the corresponding $\mbP^1$-bundle, and set $\zeta:=\mcO_{Y^+}(1)$. Now we claim that the section $S^+ \cong B$ of $\pi$ corresponding to the quotient $\mcE \to \mcO_B $ satisfies $ \zeta|_{S^+}\cong \mcO_{S^+}$, $\mcN_{S^+/Y^+}\cong \mcO_B(-L)$ and $K_{Y^+}\sim -2 \zeta$. Indeed, restricting the surjection $\pi^*\mcE \twoheadrightarrow \mcO_{Y^+}(\zeta)$ to the section $S^+$ recovers precisely the quotient defining $S^+$, thus $\mcO_{Y^+}(\zeta)|_{S^+}\cong \mcO_B$. $K_{Y^+} \sim -2\zeta$ follows from $K_B+c_1(\mcE)\sim 0$. Finally, by adjunction, $\omega_{S^+} \cong \omega_{Y^+}|_{S^+} \otimes \mcN_{S^+/Y^+}$, while $\omega_{Y^+}|_{S^+}\cong \mcO_{S^+}$ as seen above. Thus, it follows that $\mcN_{S^+/Y^+}\cong \omega_{S^+} \cong \mcO_B(-L)$.\\

Let $l^+:=E \subset S^+$. Since $\mcN_{l^+/S^+} \cong \mcO_{\mbP^1}(-1)$, it follows that $\mcN_{S^+/Y^+}|_{l^+} \cong \mcO_{\mbP^1}(-1)$. The normal bundle sequence
$$0\to \mcN_{l^+/S^+}\to \mcN_{l^+/Y^+}\to \mcN_{S^+/Y^+}|_{l^+}\to 0$$ splits, so $\mcN_{l^+/Y^+}\cong \mcO_{\mbP^1}(-1)^{\oplus 2}$. Now, notice that the morphism defined by the basepoint free linear system $|\zeta+ \pi^*H|$ contracts precisely $l^+$. Indeed, the curves intersecting $\zeta$ trivially are contained in $S^+$ and $H|_{S^+}$ contracts $l^+$. The corresponding small contraction is a klt flopping contraction (since $K_{Y^+}\cdot l^+=0$), hence admits a flop $Y^+ \dashrightarrow Y$. Let $l\subset Y$ be the flopped curve and let $S\subset Y$
be the strict transform of $S^+$.
This is an Atiyah flop.
On its common blow-up, the strict transform of $S^+$
is isomorphic to $S^+$, and the morphism to $Y$ contracts
precisely its $(-1)$-curve $l^+$.
Thus $S\cong\mbP^2$.\\

Now we choose a sufficiently general pencil in $|2\zeta|=|-K_{Y^+}|$, in particular, all its members are reduced. Its base curve $\Gamma^+$ is smooth and disjoint from $S^+$. Let $\Gamma \subset Y$ be the strict transform of $\Gamma^+$, $X^+$ be the blow up of $Y^+$ along $\Gamma^+$ and $X$ the blow up of $Y$ along $\Gamma$. Then we obtain morphisms $\phi^+: X^+ \to \mbP^1$ and $\phi: X \to \mbP^1$ defined by the basepoint free pencils; note that all fibers of $\phi, \phi^+$ are reduced. Let $\mcF^+ \subset T_{X^+}$ and $\mcF\subset T_X$ be the induced foliations.\\

Write $\beta^+:X^+\to Y^+$ and $\beta:X\to Y$ for
the blow-up morphisms.
Since $\Gamma^+$ is a smooth complete intersection of two
members of the pencil, every member is smooth along $\Gamma^+$.
Moreover, $\Gamma^+$ is Cartier on each member, so the strict
transform of each member under $\beta^+$ is isomorphic to the original member.
The same observations apply on $Y$.
We first describe the singular fibres of $\phi^+$ and $\phi$.
Since $L$ is very ample, the morphism defined by $|\zeta|$
is an embedding on $Y^+\setminus S^+$.
Products of sections of $\mcO_{Y^+}(\zeta)$ therefore
separate second-order jets on this open set.
Consequently, the locus of members of $|2\zeta|$ having
a singularity with degenerate quadratic part outside
$S^+$ has codimension at least two.
A general pencil avoids this locus, so all singularities
of its members outside $S^+$ are ordinary double points.\\

Since $\mcO_{Y^+}(2\zeta)|_{S^+}\cong\mcO_{S^+}$,
exactly one member of the pencil contains $S^+$.
Let $b_0\in\mbP^1$ be the point parametrizing this member.
As $S^+\sim\zeta-\pi^*L$, this member has the form
$S^++T^+$, where $T^+\in|\zeta+\pi^*L|$ is general.
Thus $T^+$ is smooth and meets $S^+$ transversely along
a smooth curve $A^+\in|L|$ on $S^+\cong B$.
Since $L\cdot E=1$, the curve $A^+$ meets $l^+$
transversely at a single point.\\

The pencil is regular near $l^+$ and constant on $l^+$,
so it descends near the flopping point.
Hence the Atiyah flop induces a flop
$X^+\dashrightarrow X$ over $\mbP^1$.
We use the same notation for the strict transforms of
$l^+$, $l$, $S^+$, $S$, $T^+$, and $A^+$.
The local description of the Atiyah flop shows
that the transform $T$ of $T^+$ is its blow-up at
$A^+\cap l^+$, and that $S+T$ is again a simple normal
crossings divisor.
Thus
\[
(\phi^+)^{-1}(b_0)=S^++T^+,
\qquad
\phi^{-1}(b_0)=S+T.
\]
Every singular fibre of $\phi^+$ or $\phi$ over
$\mbP^1\setminus\{b_0\}$ has only ordinary double points.\\

Since $Y^+$ is rational, Serre duality implies
$H^1(Y^+,K_{Y^+})=0$.
The restriction sequence for an anticanonical member therefore
shows that it is connected.
Thus $\phi^+$ has connected fibres, and the same holds for
$\phi$ by Stein factorization.

Let $Q^+$ be the exceptional divisor of $\beta^+$,
and let $F^+$ be a fibre of $\phi^+$.
Then
\[
F^+\sim 2(\beta^+)^*\zeta-Q^+,
\qquad
K_{X^+}\sim -2(\beta^+)^*\zeta+Q^+\sim-F^+.
\]
Since every fibre of $\phi^+$ is reduced,
$K_{\mcF^+}=K_{X^+/\mbP^1}$.
Consequently,
\[
K_{\mcF^+}\sim(\phi^+)^*\mcO_{\mbP^1}(1).
\]
The same calculation on $X$ yields
$K_{\mcF}\sim\phi^*\mcO_{\mbP^1}(1)$.
In particular, both foliated canonical divisors are nef.\\

We now construct a common MMP starting point.
Let
\[
X^+\xleftarrow{\,p^+\,}W\xrightarrow{\,p\,}X
\]
be the common blow-up of the Atiyah flop, and let
$R\cong\mbP^1\times\mbP^1$ be its exceptional divisor.
Thus $p^+$ and $p$ contract the two different rulings
of $R$, and
$\mcO_R(R)\cong\mcO_{\mbP^1\times\mbP^1}(-1,-1)$.
Let $\mcH$ be the foliation induced by
$\psi:=\phi^+\circ p^+=\phi\circ p$.\\

The centre $l^+$ is contained in $S^+$ and meets
$T^+$ transversely at the point $A^+\cap l^+$.
Near this point, choose local analytic coordinates
in which $\phi^+$ has local equation $t=xy$ and
$l^+=\{x=z=0\}$.
On the two blow-up charts, this equation becomes
$t=uy$ and $t=uvy$, respectively.
At the other points of $l^+$, the corresponding
equations are $t=u$ and $t=uv$.
Thus $\psi^{-1}(b_0)$ is reduced
and has simple normal crossings, and every fibre
of $\psi$ is reduced.\\

Let $\mu:\widetilde W\to W$ be the blow-up of the
ordinary double points in the fibres of $\psi$ over
$\mbP^1\setminus\{b_0\}$,
all of which lie away from $R$. Write $E_q$ for the
exceptional divisor over such a point $q$ and let
$\widetilde{\mcH}$ be the induced foliation.
The reduced supports of the singular fibres of
$\psi\circ\mu$ have simple normal crossings, so this
morphism is toroidal with respect to these supports
and the corresponding points of the base.
Hence $\widetilde{\mcH}$ is canonical by
Lemma~\ref{lem:toroidal-canonical}.
Near $q$ we may write $t=x^2+y^2+z^2$.
In the chart $x=u$, $y=uv$, $z=uw$, its pull-back is
$t=u^2(1+v^2+w^2)$.
Thus the fibre has multiplicity two along $E_q$,
and its differential vanishes to order one at the
generic point of $E_q$.
Since the fibres of $\psi$ are reduced, the only
ramification terms for $\psi\circ\mu$ are the $E_q$,
each with coefficient one. The ordinary blow-up
discrepancy is two, so the foliated discrepancy is
$2-(2-1)=1$. Therefore
\[
K_{\widetilde{\mcH}}=\mu^*K_{\mcH}+\sum_q E_q.
\]
For any further exceptional divisor over $\widetilde W$,
its discrepancy over $(W,\mcH)$ is its discrepancy
over $(\widetilde W,\widetilde{\mcH})$ plus its coefficient
in the pull-back of the effective divisor $\sum_q E_q$.
Both terms are nonnegative. Since the $E_q$ themselves
have discrepancy one, $\mcH$ is canonical.\\

Since all fibres of $\psi$, $\phi^+$ and $\phi$ are
reduced, the foliated canonical divisors are the
corresponding relative canonical divisors:
$K_{\mcH}=K_{W/\mbP^1}$,
$K_{\mcF^+}=K_{X^+/\mbP^1}$ and
$K_{\mcF}=K_{X/\mbP^1}$.
Both $p^+$ and $p$ are blow-ups along smooth curves,
so $K_W=(p^+)^*K_{X^+}+R=p^*K_X+R$.
Subtracting $\psi^*K_{\mbP^1}$ and using
$\psi=\phi^+\circ p^+=\phi\circ p$, we obtain
\[
K_{\mcH}
=(p^+)^*K_{\mcF^+}+R
=p^*K_{\mcF}+R.
\]
Since $R$ has discrepancy one over both targets
and $\mcH$ is canonical, the same discrepancy
comparison shows that $\mcF^+$ and $\mcF$ are canonical.
Since $\psi$ contracts $R$ to a point,
$K_{\mcH}\cdot e=-1$ for a curve $e$ in either ruling
of $R$.
Both $p^+$ and $p$ have relative Picard number one,
so they are $K_{\mcH}$-negative divisorial contractions.
Their targets have nef foliated canonical divisors.
Hence $(X^+,\mcF^+)$ and $(X,\mcF)$ are both minimal
models obtained by running the MMP from $(W,\mcH)$.\\

Finally, $X$ and $X^+$ are not isomorphic.
The surface $S\cong\mbP^2$ is disjoint from $\Gamma$,
so it remains a copy of $\mbP^2$ in $X$.
On the other hand, $X^+$ contains no surface isomorphic
to $\mbP^2$.
Indeed, every morphism $\mbP^2\to\mbP^1$ is constant.
Since $B\cong\mathbb F_1$ is a $\mbP^1$-bundle over
$\mbP^1$, every morphism $\mbP^2\to B$ is constant,
and the same is then true for every morphism
$\mbP^2\to Y^+$.
If $X^+$ contained a copy of $\mbP^2$, its image under
$\beta^+$ would therefore be a point.
This is impossible because every fibre of $\beta^+$
has dimension at most one.
Thus the two minimal models are not isomorphic.

\bibliographystyle{hep}
\bibliography{ref}

\end{document}